\documentclass[11pt]{article}

\usepackage{framed,amsfonts,amsmath,graphicx,tikz,amsthm,fullpage}
\usetikzlibrary{arrows.meta}

\newtheorem{definition}{Definition}

\usepackage{comment}
\newcommand{\commentAlt}[1]{\ignorespaces}
\newcommand{\commentLongAlt}[1]{\ignorespaces}

\title{Techniques for Taming Temporal Graphs\footnote{This material has been published in revised form in \emph{Surveys in Combinatorics 2026} edited by Gagarin, Behrend, Lettington and Aliev \texttt{https://doi.org/10.1017/9781009766012}. This version is free to view and download for private research and study only. Not for re-distribution or re-use.}}

\author{Kitty Meeks \\ School of Computing Science, University of Glasgow}

\begin{document}

\maketitle

\begin{abstract}
Temporal graphs, in which the vertex-set remains fixed but the edge-set is subject to discrete changes over time, provide a useful formalism for modelling many real-world datasets, from social networks to transport networks.  However, many fundamental concepts and results in graph theory do not transfer in a natural way to the temporal setting, and, in particular, even basic algorithmic questions become much more computationally challenging.  In this article, we provide an overview of recent attempts to identify tractable cases for computational problems on temporal graphs, via the framework of parameterised complexity, and reflect on the major challenges in addressing this goal.
\end{abstract}

\section{What are temporal graphs?}

When planning a train journey from Glasgow to Cardiff, I can see from looking at a UK train map that I will likely need to change trains at least twice; but, based on the map alone, there are several options, and it is not clear which of these is best.  What do I mean by best?  There may be a number of considerations.  For example, I may want to have the shortest possible journey time.  But this might come at the cost of having a very short time to change somewhere along the route, meaning that, even in the event of a short delay to my first train, I would reach Cardiff much later than intended.  On the other hand, I am unwilling to break the journey overnight in an intermediate city, and ideally I would like to avoid waiting for several hours to change train.  I may also have constraints on what time I will be able to depart Glasgow in the morning, and might have a specific deadline for the time by which I must reach Cardiff.  The basic train map, which captures only information about the existence of a train route between pairs of stations, does not provide the information I need to take into account any of these considerations: I also need information about the \emph{times} at which trains run.

This example illustrates the difference between the kind of graphs encountered in an introductory combinatorics course -- which, for the rest of this article, will be referred to as \emph{static} graphs -- and temporal graphs, in which edges appear and disappear over time.  Such graphs are not just useful for planning train journeys: they arise in many other settings, from social networks to communication networks.  For example, when considering the spread of disease through a network, the order in which the connections occur is crucial: if I catch a cold on the train while travelling to a conference, I can pass it on to all the other participants, but this is not true if I catch it on the train going home.  The same is true for spread of information, where we might be interested either in maximising the efficacy of our advertising campaign or in taking interventions to slow the spread of dangerous misinformation.

Temporal graphs, in which edges are subject to discrete changes over time, therefore offer a useful and flexible formalism for many kinds of real-world networks, and there has been a rapid growth in the volume of literature on the topic in the last decade.  However, most intuition from static graph theory fails to transfer to the temporal setting, and natural computational problems -- many of which are already known to be intractable in the static setting -- typically become much more challenging to solve.  In this article, we review some recent successes and failures in the attempt to understand structural restrictions that can be imposed on temporal graphs to rule out some of the more challenging behaviour and hopefully obtain algorithms that are tractable in at least some cases.

We mainly address this question from the perspective of parameterised complexity, a framework that has proved hugely successful in isolating the aspects of computational problems on static graphs that lead to intractability (several textbooks provide extensive background on this field \cite{ParamAlgs,DowneyFellows1,DowneyFellows2,FlumGrohe}).  This involves a multivariate approach to understanding the running time of algorithms, and the goal is to restrict the exponential behaviour to one or more parameters rather than the entire input size.  Parameters of interest typically capture some property of the problem (e.g., the number of vertices in a clique we are hoping to find) or of the input (e.g., the maximum degree of the input graph).  The goal is to devise a so-called fpt-algorithm, whose running time is bounded by $f(k)\cdot n^c$ where $n$ is the total input size, $k$ is the parameter (or sum of parameters), $f$ is an arbitrary computable function (typically exponential) and $c$ is a constant that does not depend on $k$; problems admitting such an algorithm are said to be \emph{fixed-parameter tractable} and belong to the class FPT.  Crucially, such an algorithm runs in polynomial time if the parameter(s) are bounded by a constant, and, furthermore, the exponent of the polynomial does not depend on the parameter value.  The search for algorithms of this kind that involve a parameter describing the structure of the graph can thus be viewed as a more general approach than that of seeking polynomial-time algorithms for specific graph classes.  The theory of parameterised complexity also includes a framework for proving that (up to widely-believed complexity theoretic assumptions) specific parameterised problems do not belong to FPT; this is most commonly done by showing that the problem is hard for some level of the so-called \emph{W-hierarchy}, for example that it is W[1]-hard.  In some cases, it is also possible to rule out the existence of an fpt-algorithm using tools from classical complexity, by showing that the problem is already NP-hard for constant values of the parameter.

In the remainder of this section, we introduce our formalism for temporal graphs and some key notions and definitions, then discuss some of the challenges in defining temporal analogues of well-known graph theoretic concepts.  The remaining sections discuss two different families of parameters that have been defined for temporal graphs: those that are based in some way on parameters for static graphs, including various measures of ``tree-likeness'' and other forms of regular structure, and those that are inherently temporal and do not have any analogue in the static setting.  We do not attempt to give an exhaustive treatment of all the FPT results in the literature with respect to different families of parameters for temporal graphs; rather, we introduce a handful of well-studied problems on temporal graphs, which serve to illustrate many of the complexity trends observed more generally.

\subsection{A mathematical model of temporal graphs}

\begin{figure}
\begin{center}
\begin{tikzpicture}[xscale=.7,yscale=.7,knoten/.style={thick,circle,draw=black,fill=white},edge/.style={very thick}]
 
		\node[knoten] (a) at (0,0) {};
		\node[knoten] (b) at (0,4) {};
		\node[knoten] (c) at (4,4) {};
		\node[knoten] (d) at (4,0) {};

		\draw[edge] (a) to (b);
		\draw[edge] (b) to (c);
		\draw[edge] (c) to (d);
		\draw[edge] (d) to (a);
		\draw[edge] (a) to (c);

		\node (1) at (-0.5,2) {$1,3$};
		\node (2) at (2,4.5) {$1,2,4$};
		\node (3) at (4.5,2) {$3$};
		\node (4) at (2,-0.5) {$2,4$};
		\node (5) at (2.5,1.5) {$2,3$};
		
		\end{tikzpicture}
		
\end{center}

\vspace{24pt}

\begin{center}
\begin{tikzpicture}[xscale=.6,yscale=.6,knoten/.style={thick,circle,draw=black,fill=white},edge/.style={very thick}]
 
		\node[knoten] (a1) at (0,0) {};
		\node[knoten] (b1) at (0,4) {};
		\node[knoten] (c1) at (4,4) {};
		\node[knoten] (d1) at (4,0) {};

		\draw[edge] (a1) to (b1);
		\draw[edge] (b1) to (c1);
		
		\node (g1) at (2,-1) {$G_1$};
		
		\node[knoten] (a2) at (6,0) {};
		\node[knoten] (b2) at (6,4) {};
		\node[knoten] (c2) at (10,4) {};
		\node[knoten] (d2) at (10,0) {};

		\draw[edge] (b2) to (c2);
		\draw[edge] (d2) to (a2);
		\draw[edge] (a2) to (c2);
		
		\node (g2) at (8,-1) {$G_2$};

		\node[knoten] (a3) at (12,0) {};
		\node[knoten] (b3) at (12,4) {};
		\node[knoten] (c3) at (16,4) {};
		\node[knoten] (d3) at (16,0) {};

		\draw[edge] (a3) to (b3);
		\draw[edge] (c3) to (d3);
		\draw[edge] (a3) to (c3);
		
		\node (g3) at (14,-1) {$G_3$};
		
		\node[knoten] (a4) at (18,0) {};
		\node[knoten] (b4) at (18,4) {};
		\node[knoten] (c4) at (22,4) {};
		\node[knoten] (d4) at (22,0) {};

		\draw[edge] (b4) to (c4);
		\draw[edge] (d4) to (a4);
		
		\node (g4) at (20,-1) {$G_4$};

		\end{tikzpicture}
		
\end{center}
\caption{A temporal graph in which edges are labelled with their active times (top).  This can alternatively be expressed as a sequence of snapshot graphs, on the same vertex set (below), with the $i^{th}$ graph containing the edges active at time $i$.}
\label{fig:temp-example}
\commentAlt{Figure~\ref{fig:temp-example}: Two graphical representations of a temporal graph.  The first labels the edges of the underlying graph with their active times, while the second gives a sequence of static snapshot graphs, each showing the edges that appear at the appropriate time.}
\commentLongAlt{Figure~\ref{fig:temp-example}: An illustration of a temporal graph on four vertices.  Edge $ab$ is active at times $1$ and $3$, $ac$ is active at times $2$ and $3$, and $bc$ is active at time $1$, $2$ and $4$, $cd$ is active at time $3$ and $cd$ is active at times $2$ and $4$.  This can also be represented as a sequence of static snapshot graphs: $G_1$ has edges $ab$ and $bc$; $G_2$ has edges $ac$, $bc$ and $ad$; $G_3$ has edges $ab$, $ac$ and $cd$; $G_4$ has edges $bc$ and $ad$.}
\end{figure}
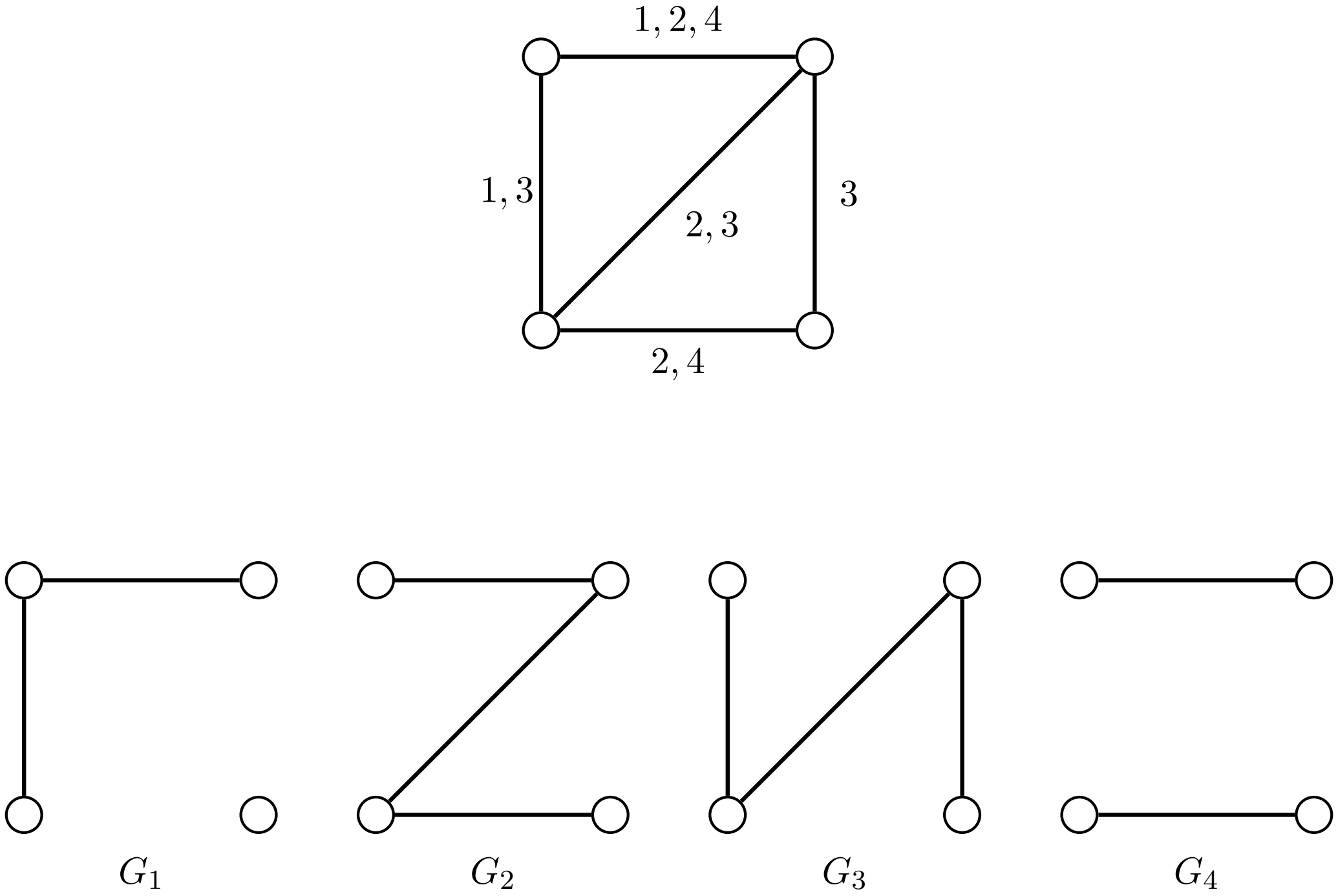

In this article, we will adopt the formalism for temporal graphs which is most widespread in the recent algorithmic literature on the topic; this definition is widely credited to Kempe, Kleinberg and Kumar~\cite{KKK02_connectivity}, building on previous work by Berman \cite{Berman96}.  In this definition, a temporal graph is defined to be a pair $\mathcal{G} = (G,\lambda)$, where $G = (V,E)$ is a graph, and $\lambda: E \rightarrow 2^{\mathbb{N}}$ is a function assigning a (non-empty) subset of times to each edge.  A graphical illustration of a temporal graph is given in Figure~\ref{fig:temp-example}.  We call the static graph $G$ the \emph{underlying graph} or \emph{footprint}, and, for each edge $e$, we say that $e$ is \emph{active} or \emph{appears} at the times in $\lambda(e)$.  The \emph{lifetime} of $\mathcal{G}$, written $\Lambda(\mathcal{G})$, is the maximum time at which any edge appears, i.e. $\max_{e \in E(G)} \lambda(e)$; we typically assume without loss of generality that at least one edge in the graph is active at time 1.  Unless otherwise stated, we assume throughout this article that all temporal graphs have finite lifetime; this is important for algorithmic purposes as it ensures we do not need infinitely large inputs to encode temporal graphs.  Temporal graphs with infinite lifetime and finite representation are also possible if we consider \emph{periodic} temporal graphs, in which we specify only the appearances of edges over the first $p$ timesteps, after which they are assumed to repeat infinitely (so an edge $e$ appears at all times $\{ip+t: t \in \lambda(e), i \in \mathbb{N} \cup \{0\}\}$).

Sometimes it is convenient to describe this model in one of two equivalent ways.  The first is to describe the temporal graph $\mathcal{G}$ as a triple $(V, \mathcal{E}, \Lambda)$, where $V$ is the vertex-set, $\mathcal{E}$ is a set of \emph{time-edges} (that is, pairs $(\{u,v\},t)$ where $u, v \in V$ and $t \in \mathbb{N}$, such that the edge $uv$ appears at time $t$ in $\mathcal{G}$), and $\Lambda$ is the lifetime (we note that the lifetime can be deduced from the set of edges, but, for algorithmic purposes, it is often convenient to assume we can access this value directly without having to examine a large number of time-edges).  The second is to represent $\mathcal{G}$ as a sequence $G_1, G_2,\dots,G_{\Lambda}$ of static graphs, where $G_i = (V, E_i = \{e \in E(G): i \in \lambda(e)\})$.  This second representation is often conceptually helpful, but is inefficient of space if many of the edges appear at only a small proportion of the timesteps.

A number of other models, and generalisations of the one described here, have also been considered in the literature; Casteigts, Flocchini, Quattrociocchi, and Santoro~\cite{CasteigtsSurvey} discuss the relationships between various models arising in different application areas.  Here we comment briefly on two particularly natural generalisations.  The first is to associate with each edge a \emph{latency} or travel time in addition to its list of active times.  This is a very natural generalisation in the context of transport networks: not all rail journeys take the same time.  However, in many cases, we can effectively simulate different (integral) travel times using the simpler model (as described above), in which all edges implicitly have unit travel time, simply by subdividing each edge an appropriate number of times.  This strategy can also be used to simulate different travel times at different departure times (such as a high-speed train departing at 9am versus a slower, local train departing at 10am), and only fails in settings where introducing extra vertices causes problems (for example, if we are interested in the number of distinct vertices visited).  In the study of certain specific problems, a model has been considered in which different costs are associated with different edges and potentially different departure and arrival times \cite{Orienteering}; this could be natural in the context of fuel consumption for a car journey, as it might be possible to take a faster, but geographically longer route, or a slower, but more fuel-efficient option with the same departure time, and moreover, the costs associated with each would vary throughout the day depending on the amount of congestion.  However, we mention these models here only for the sake of completeness; in the rest of the article we assume identical travel times and costs for all edges.

We conclude this section by considering what is meant by the size of a temporal graph, as the size of the input is crucial for determining the efficiency or otherwise of algorithms.  For a static graph, we would typically consider the size of a graph to be $O(|V| + |E|)$ (since an adjacency-list representation can encode the graph using this number of $\log |V|$-bit words), and describe an algorithm running in time $O(|V| + |E|)$ as linear-time; however, if we are interested only in whether an algorithm runs in time polynomial in the input size, we can just as well take the input size to be $O(|V|^2)$.  In the temporal world, however, we also have to take into account the lifetime of the graph, as there is no reason to assume any relationship (or, in particular, a polynomial one) between the number of vertices and the number of timesteps: we might consider a small graph over a very long time period, or a very large one for only a few timesteps.  Thus, we consider an algorithm to run in polynomial time on a temporal graph if its running time is bounded by a function that is polynomial in both the number of vertices and the lifetime.

\subsection{Turning problems temporal}\label{Sec:TurningTemp}

One of the exciting but also challenging aspects of studying temporal graphs is the fact that there is rarely a single natural way to define the temporal analogue of well-known graph theoretic concepts.  This becomes clear even when considering a concept as fundamental as that of walks and paths.

\begin{figure}
\centering
		\begin{tikzpicture}[xscale=.7,yscale=.7,knoten/.style={thick,circle,draw=black,fill=white},edge/.style={very thick}]
 
		\node[knoten] (a) at (-4,4) {};
		\node[knoten] (b) at (0,4) {};
		\node[knoten] (c) at (4,4) {};
		\node[knoten] (d) at (4,0) {};
		\node[knoten] (f) at (8,4) {};
		\node[knoten] (e) at (0,0) {};

		\draw[edge] (a) to (b);
		\draw[edge] (b) to (c);
		\draw[edge] (c) to (d);
		\draw[edge] (d) to (e);
		\draw[edge] (e) to (b);
		\draw[edge] (c) to (f);

		\node (1) at (-0.8,2) {$4,6$};
		\node (2) at (2,4.5) {$2,7$};
		\node (3) at (4.5,2) {$3$};
		\node (4) at (2,-0.5) {$5,7$};
		\node (5) at (-2,4.5) {$1,2$};
		\node (7) at (6,4.5) {$9,10$};
		
		\node (la) at (-4.5,4.5) {$a$};
		\node (lb) at (0,4.7) {$b$};
		\node (lc) at (4,4.7) {$c$};
		\node (ld) at (8.5,4.5) {$d$};
		\node (le) at (-0.5,-0.5) {$e$};
		\node (lf) at (4.5,-0.5) {$f$};
		\end{tikzpicture}
\caption{In this temporal graph, there is no $2$-restless temporal path from $a$ to $d$, but there is a $2$-restless temporal walk ($abcfebcd$).}
\label{fig:restless}
\commentAlt{Figure~\ref{fig:restless}: A temporal graph with edges $ab$ (active at times $1$ and $2$), $bc$ (active at times $2$ and $7$), $cd$ (active at times $9$ and $10$, $be$ (active at times $4$ and $6$, $cf$ (active at time $3$), and $ef$ (active at times $5$ and $7$).}
\end{figure}
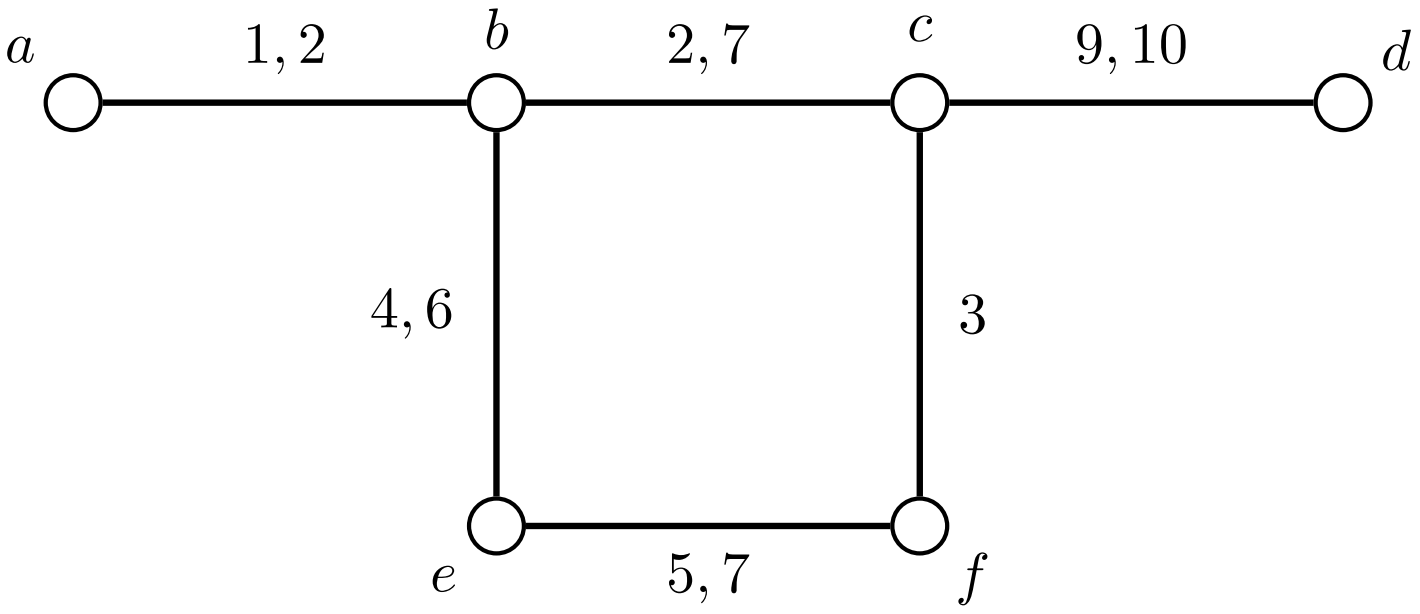

It is easy to argue that a walk or path in a temporal graph should ``respect time'', meaning that each edge traversed is associated with one of the times at which it is active, and that these times should be increasing, or at least non-decreasing, along the walk or path (if we require that the times are increasing, this gives the notion of a \emph{strict} temporal walk/path, whereas requiring only that they are non-decreasing gives a \emph{non-strict} walk/path).  This requirement is natural in the context of most applications of temporal graphs: one cannot depart on a train from a given station before arriving there on the previous leg of the journey, while information or disease can only spread along a sequence of contacts that occur in chronological order.  Another reasonable requirement we might want to place on our temporal walks and paths is that the number of timesteps spent waiting at any intermediate vertex does not exceed some given bound; such walks and paths have been termed \emph{restless}.  More specifically, a temporal path or walk is said to be \emph{$\Delta$-restless} if the number of timesteps spent at each intermediate vertex is no more than $\Delta$ \cite{Casteigts21_restless}.  This restriction is again natural for many applications: we would not normally accept a week-long wait at an intermediate train station on our journey, and, for many diseases, an individual will only remain infectious (and thus able to transmit the disease through a further contact) for a limited time after becoming infected.  However, introducing this restriction also has some surprising consequences: as illustrated in Figure~\ref{fig:restless}, it is possible that there is a restless temporal walk but not a restless temporal path from $u$ to $v$, and moreover, the problem, \textsc{Restless Temporal Path}, of determining the existence or otherwise of a restless temporal path from $u$ to $v$ is NP-complete \cite{Casteigts21_restless}.  

There are more choices to make if we want to define an analogue of shortest paths in temporal graphs.  Of course, one option is to copy exactly the definition from static graphs, and define the shortest path to be the one containing the fewest edges; this is indeed the standard definition of \emph{shortest temporal path}.  However, there are other notions of optimality that might be equally or more relevant in many applications of temporal graphs.  Returning to the idea of train journeys, the shortest path corresponds to the journey with fewest changes, but we might prefer the \emph{fastest} temporal path, with the smallest difference between departure and arrival time, or the \emph{foremost} temporal path, which reaches the destination at the earliest time.

\begin{figure}
\begin{center}
\begin{tikzpicture}[xscale=.7,yscale=.7,knoten/.style={thick,circle,draw=black,fill=white},edge/.style={very thick}]
 
		\node[knoten] (a) at (0,0) {};
		\node[knoten] (b) at (0,4) {};
		\node[knoten] (c) at (4,4) {};
		\node[knoten] (d) at (4,0) {};

		\draw[edge] (a) to (b);
		\draw[edge] (b) to (c);
		\draw[edge] (c) to (d);
		\draw[edge] (d) to (a);

		\node (1) at (-0.5,2) {$1$};
		\node (2) at (2,4.5) {$3$};
		\node (3) at (4.5,2) {$2$};
		\node (4) at (2,-0.5) {$4$};
		
		\end{tikzpicture}
\end{center}
\caption{A temporal graph on $4$ vertices in which no subtree is a spanner.}
\label{fig:no-span-tree}
\commentAlt{Figure~\ref{fig:temp-example}: A four-vertex cycle, in which each edge is active at exactly one time; around the cycle, these times are $1$, $3$, $2$ and $4$.}
\end{figure}
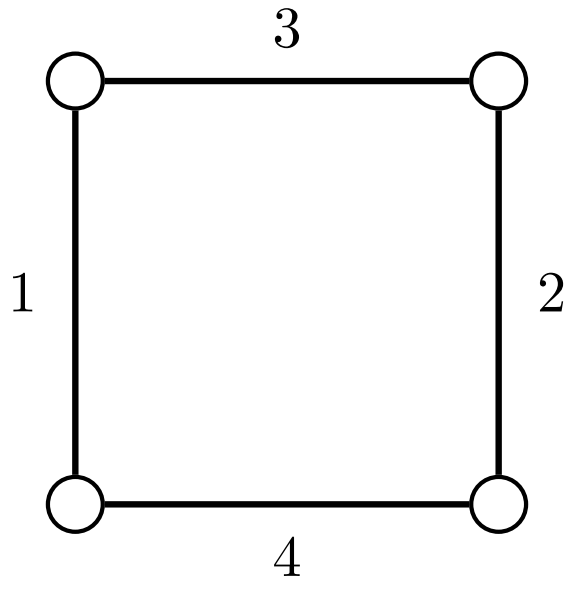

Beyond paths, the notion of connectivity poses further challenges when translated to the temporal setting.  As for directed paths in digraphs, the existence of a temporal path from $u$ to $v$ does not imply the existence of one from $v$ to $u$; but here, as well as lacking reflexivity, we also do not have transitivity, as it might be that all temporal paths from $y$ to $z$ depart before any temporal path from $x$ arrives at $y$.  These issues make reasoning about so-called \emph{temporal spanners}, subgraphs containing a temporal path from every vertex to every other (and hence a natural temporal analogue of spanning trees) very challenging.  The example in Figure~\ref{fig:no-span-tree} illustrates that temporal graphs do not necessarily admit spanners whose underlying graphs are trees, but it was initially conjectured that any temporal graph on $n$ vertices might still admit a spanner with $O(n)$ edges.  This was soon disproved, with a lower bound of $O(n \log n)$ (based on hypercubes \cite{KKK02_connectivity}), and in fact, it turns out that, in general, it is not possible to guarantee the existence of a temporal spanner with $o(n^2)$ edges \cite{AxiotisFotakis}.  Even in the very special case, in which the underlying graph is complete, the number of edges required for a spanner is not known: in this case, $O(n \log n)$ edges have been shown to suffice \cite{Casteigts21_spanners}, but it is open whether linear-sized temporal spanners can be guaranteed here.

Under the broad theme of connectivity, another compelling example of how the choice between different, equally reasonable, temporal interpretations of a question can lead to dramatically different behaviour comes from the search for a temporal analogue of Menger's theorem.  Kempe, Kleinberg, and Kumar~\cite{KKK02_connectivity} demonstrated that a natural translation of this classical result to the temporal setting fails, giving an example of a temporal graph in which there are no two disjoint (non-strict) temporal paths between vertices $s$ and $z$, but there is no single vertex (other than $s$ and $z$) whose deletion destroys all $s$-$z$ paths.  Building on this, they further demonstrated that it is NP-hard to compute the number of disjoint $s$-$z$ paths.  Later, Mertzios, Michail, and Spirakis~\cite{Mertzios19_connectivity} showed that a reasonable analogue of Menger's theorem can, however, be obtained by changing the definitions: their requirement for disjointness of temporal paths is that they should be \emph{out-disjoint}, meaning that they never leave from or arrive at the same node at the same time; and, rather than considering the number of vertices that must be deleted to disconnect $s$ and $z$, they instead consider the number of (vertex,time) pairs $(v,t)$ required so that deleting all edges leaving $v$ at time $t$ destroys all strict temporal paths from $s$ to $z$.

It is not just defining problems that poses major challenges in the temporal setting, but also solving them algorithmically.  We have already seen that deciding whether there exists a specific (and natural) kind of temporal path between two vertices is NP-complete, while the static analogue can easily be solved in linear time.  Another example comes from the following problem, a temporal analogue of deciding whether a static graph is Eulerian (also called \textsc{Eulerian Trail} in some literature).

\begin{framed}
\noindent
\textsc{TempEuler}\\
\textit{Input:} A temporal graph $\mathcal{G}$.\\
\textit{Question:} Is there a strict temporal walk in $\mathcal{G}$ that traverses every edge of the underlying graph exactly once?
\end{framed}

\noindent
While the static analogue can be solved in linear time simply by examining the degrees of the vertices, this temporal analogue is NP-complete even under strong restrictions on the input (which will be discussed in more detail later) \cite{EdgeExploration,MarinoEuler}.  An even more extreme example arises in the following problem, whose static analogue is trivial as the answer is always ``yes''.

\begin{framed}
\noindent
\textsc{StarExp}$(c)$\\
\textit{Input:} A temporal graph $\mathcal{G}$ whose underlying graph is a star, where the number of active times for each edge is at most $c$.\\
\textit{Question:} Is there a temporal walk, starting and finishing at the centre of the star, that visits every vertex?
\end{framed}

\noindent
This problem is known to be NP-complete for every $c \geq 4$ \cite{StarExp,EdgeExploration}.


\section{Temporal analogues of static graph parameters}

In this section, we discuss the various ways in which well-known parameters from the static setting can be generalised to temporal graphs -- often in several different ways -- and how successful these generalisations have been in the quest for tractability.

\subsection{Measures of ``tree-likeness''}\label{Sec:Tree-like}

When faced with an NP-hard problem on static graphs, one of the first questions we ask when looking for tractable special cases is whether the problem is polynomial-time solvable on trees (or, more generally, forests); very often, the answer is yes, and, in many cases, the same ideas can be generalised to other classes of graphs that are sufficiently ``tree-like'' in some suitable sense.  There are several ways in which to define how tree-like a graphs is.  Perhaps the most obvious option is to consider how much the graph must be modified to obtain a forest: this leads us to two well-studied parameters, the \emph{feedback edge number} and the \emph{feedback vertex number}, which are the smallest number of edges and vertices respectively that must be deleted from the graph in order to obtain a forest.  More generally, graphs with small \emph{treewidth} exhibit structure that often makes it possible to generalise dynamic programming approaches used to solve computational problems on trees; formally, treewidth is defined as follows.

\begin{definition}
A pair $(T,\mathcal{B})$ is a \emph{tree decomposition} of $G$ if $T$ is a tree and $\mathcal{B} = \{\mathcal{B}_s: s \in V(T)\}$ is a collection of non-empty subsets of $V(G)$ (or \emph{bags}), indexed by the nodes of $T$, satisfying:
\begin{enumerate}
\item[(1)] for all $v \in V(G)$, the set $\{ s \in T : v \in \mathcal{B}_s \}$ is nonempty and induces a connected subgraph in $T$,
\item[(2)] for every $e=uv \in E(G)$, there exists $s \in V(T)$ such that $u,v \in \mathcal{B}_s$.
\end{enumerate}
The \emph{width} of the tree decomposition $(T,\mathcal{B})$ is defined to be $\max \{ |\mathcal{B}_s| : s \in V(T) \} - 1$, and the \emph{treewidth} of $G$ is the minimum width over all tree decompositions of $G$.
\end{definition}

A celebrated metatheorem of Courcelle \cite{CourcelleI,CourcelleIII} tells us that any problem definable in monadic second-order logic\footnote{For a formal statement of the theorem, and further background on monadic second-order logic, we refer the reader to \cite{CourcelleBook,FlumGrohe}.} can be solved in linear time on graphs whose treewidth is bounded by a constant; this directly implies the existence of an fpt-algorithm for the problem parameterised by treewidth.  If either the feedback edge number or the feedback vertex number of a graph is bounded, this implies that the treewidth is bounded, so fixed-parameter tractability for many problems with respect to these parameters also follows from Courcelle's theorem; however, in some cases considering the more restrictive parameter of feedback edge/vertex number allows the design of an fpt-algorithm when no such algorithm is known with respect to treewidth, or allows the design of an fpt-algorithm with a faster running time \cite{Chakraborty25_locatingDom,Balaban24_twin,Kratsch10_GI}.  

An even more restrictive parameter, the \emph{vertex cover number}, is the minimum size of a set $X$ of vertices such that every edge has at least one endpoint in $X$, so deleting all vertices in $X$ leaves an edgeless graph (which is a very special kind of forest).  Bounding this parameter places very strong restrictions on the graph structure (in addition to bounding the feedback edge and vertex numbers), and leads to efficient parameterised algorithms even for problems that are intractable when parameterised by feedback edge or vertex number \cite{Enciso09_ECP,Fiala11_coloring,Modularity}. 

So, how can we apply any of these parameters in the temporal setting?  A first approach is to ignore the temporal information in the graph, and consider only the structure of the underlying static graph.  Several problems related to reachability in temporal graphs become polynomial-time solvable when the underlying graph is a tree \cite{Uncertainty,DelayBetter,Tardis}.  Some path-related problems (counting the number of foremost or fastest temporal paths between a given pair of vertices, or determining the existence of a restless temporal path between two vertices) are in FPT parameterised by the feedback edge number of the underlying graph, although the latter is W[1]-hard when parameterised by the feedback vertex number of the underlying graph.

However, examples such as these seem to be the exception rather than the norm.  There are numerous examples of problems that remain hard even when the underlying graph is very highly restricted.  We have already seen one example: \textsc{StarExp} is by definition a problem in which the underlying graph is a star, and yet this is NP-hard even if each edge is active at only four times.  Another example of a problem that is hard when the underlying graph is a star is the following natural temporal analogue of \textsc{Vertex Cover} \cite{Akrida20_VC}.

\begin{framed}
\noindent
\textsc{Temporal Vertex Cover}\\
\textit{Input:} A temporal graph $\mathcal{G} = (G,\lambda)$ with lifetime $\Lambda$ and a natural number $k$.\\
\textit{Question:} Does there exist a set $X \subseteq V(G) \times \Lambda$, with $|X| \leq k$, such that, for every $uv \in E(G)$, there exists $t \in \lambda(uv)$ such that $\{(u,t),(v,t)\} \cap X \neq \emptyset$?
\end{framed}

A third example of a natural temporal problem that remains intractable even on a very restricted class of trees is the following temporal analogue of the maximum matching problem, a classic example of a non-trivial problem that admits a polynomial-time algorithm on static graphs.

\begin{framed}
\noindent
\textsc{$\Delta$-Temporal Matching}\\
\textit{Input:} A temporal graph $\mathcal{G} = (G,\lambda)$ and a natural number $k$.\\
\textit{Question:} Does there exist a set $Y \subseteq \bigcup_{e \in E(G)} \{(e,t): t \in \lambda(e)\}$ with $|Y| \geq k$ such that, for all $(e_1,t_1), (e_2,t_2) \in Y$ either $e_1 \cap e_2 = \emptyset$ or $|t_2 - t_1| \geq \Delta$.
\end{framed}

\noindent
In other words, edge appearances in our matching must either have no endpoints in common, or appear sufficiently far apart in time; this is a natural model of a situation in which there is some recovery time $\Delta$ which must pass before a vertex can be reused in a new matching edge.  This problem is known to be NP-hard even when the underlying graph is a path and $\Delta = 2$ \cite{TempMatch}.

A second natural way to apply static parameters in the temporal setting would be to restrict the structure of each snapshot.  However, this imposes even less structure on the temporal graph than restricting the underlying graph.  Indeed, for a large number of problems, it is possible to create an equivalent instance (in the sense that the answer to the problem is guaranteed to be the same), even if the timings of edges are spread out so that very few edges (sometimes just a single edge) appear at each timestep.  A simple example of this is given by Bumpus and Meeks \cite{EdgeExploration}, who adapt the original NP-hardness proof for the following problem \cite{EdgeDel} to show that the problem remains NP-hard even when there is at most one active edge at every time.  The \emph{(strict) reachability} of a vertex $v$ in a temporal graph is the number of vertices $u$ such that there exists a (strict) temporal path from $v$ to $u$ (with the convention that every vertex reaches itself); this is a crucial concept when considering the spread of information or infection.

\begin{framed}
\noindent
\textsc{Singleton Minimum Temporal Reachability Edge Deletion (SingMinReachDelete)}\\
\textit{Input:} A temporal graph $\mathcal{G}=(G,\lambda)$, a vertex $v_s \in V(G)$ and positive integer $r$.\\
\textit{Question:} What is the cardinality of the smallest set of time-edges $E$ such that the vertex $v_s$ has temporal reachability at most $r$ after their deletion from $\mathcal{G}$?
\end{framed}

\noindent More generally, a similar approach is often possible for problems involving paths or reachability (without waiting time constraints).

There are, however, a few examples where very strong restrictions on the individual snapshots lead to efficient algorithms.  For example, the problem \textsc{Temporal Vertex Cover} introduced above can be solved efficiently if the maximum degree in any snapshot is at most one; but this problem is already intractable when degree two vertices are allowed in each snapshot \cite{Herrmann25_VC}.

These results suggest that we need to take into account the temporal information in the graph in order to obtain more useful measures of how tree-like a temporal graph is.  As in the static setting, one very natural way to define such parameters is in terms of the number of deletion operations needed to destroy all cycles.  However, in the temporal setting, there are, unsurprisingly, more options for what a deletion operation could involve as well as for what it means to destroy all cycles.

A good illustration of this comes from the attempt to define a temporal analogue of the feedback edge number in static graphs.  Haag, Molter, Niedermeier, and Renken~\cite{Haag22_Feedback} introduce four temporal versions of this parameter: the goal is to delete edges (at all times) or edge-appearances (at specific times) so that all temporal cycles are destroyed; there is a further choice as to whether the time labels on consecutive edges in temporal cycles must be strictly or non-strictly increasing.  This gives rise to four variants of the problem: 
\begin{itemize}
\item the \emph{(strict) temporal feedback connection number}, which is the number of edges of the underlying graph that must be deleted to remove all (strict) temporal cycles, and
\item the \emph{(strict) temporal feedback edge number}, which is the number of edge-appearances (i.e. (edge,time) pairs) that must be deleted to remove all (strict) temporal cycles.
\end{itemize}
It is clear that the (strict) temporal feedback connection number is always upper bounded by the feedback edge number of the underlying graph, since destroying all cycles in the underlying graph certainly ensures that there are no temporal cycles remaining.  The same is not true, however, for the (strict) temporal feedback edge number, as edges in a minimum feedback edge set for the underlying graph may appear at a very large number of timesteps, making them costly to delete in this version.

In contrast with the static setting, where the feedback edge number can be calculated directly from the numbers of vertices and edges in the graph, it turns out that all four versions of this parameter are NP-hard to compute \cite{Haag22_Feedback}.  The use of these analogues of the feedback edge number in designing fpt-algorithms for temporal graph problems has not yet been thoroughly investigated.

As for temporal versions of the feedback edge number, there are many ways in which the feedback vertex number could be translated to the temporal setting, but only one has seen much attention in the literature thus far, namely, the \emph{timed feedback vertex number}, first introduced by Casteigts, Himmel, Molter, and Zschoche~\cite{Casteigts21_restless}.

\begin{definition}
A \emph{timed feedback vertex set} of $\mathcal{G} = (G=(V,E),\lambda)$ is a set $X\subseteq V\times[T]$ of vertex appearances such that the underlying graph of $\mathcal{G}'=((V,E'),\lambda')$ is a forest, where for each edge $uv \in E$, we have $\lambda'(e) = \lambda(e) \setminus (\{t: (u,t) \in X\} \cup \{t: (v,t) \in X\})$, and $E'$ is defined to be $\{e \in E: \lambda'(e) \neq \emptyset\}$.
The \emph{timed feedback vertex number} of $\mathcal{G}$ is the minimum cardinality of a timed feedback vertex set of $\mathcal{G}$.
\end{definition}

\noindent
The timed feedback vertex number tells us the number of vertex appearances that must be deleted so that all cycles are destroyed in the \emph{underlying} graph.  This parameter has proved particularly useful in solving intractable problems relating to paths in temporal graphs: both the problem of determining whether there exists a $\Delta$-restless temporal path between two vertices $u$ and $v$ \cite{Casteigts21_restless}, and the problem of counting all optimal foremost or fastest temporal paths between $u$ and $v$ \cite{CountingPaths} have been shown to be in FPT with respect to this parameter.

Given the huge success of treewidth in the design of efficient parameterised algorithms for static graph problems, a key question in measuring the tree-likeness of temporal graphs is whether there is a useful temporal analogue of treewidth.  The answer to this question is both yes and no: there are numerous ways in which we could hope to define and leverage treewidth in temporal graphs, but while each of these approaches has enjoyed some isolated success, none comes close to equalling the broad applicability of static treewidth.  One initially appealing approach is to define a relational structure that captures temporal information as well as the structure of the underlying graph, and leverage the generalisation of Courcelle's theorem to relational structures \cite[Theorem~9.21]{CourcelleBook}.  While there has been some success using this approach, in many cases, an additional parameter -- such as the maximum degree of the underlying graph, or the lifetime -- also needs to be restricted to recover tractability \cite{EdgeDel,Tardis}.  Another promising direction is to consider the treewidth of the \emph{static expansion} of a temporal graph, but this has not yet found wide applicability.  Given the difficulty of finding a good treewidth analogue for directed graphs \cite{DigraphWidth}, it is perhaps not so surprising that this search has had limited success in the temporal setting.  For further discussion on the various analogues of treewidth that have been defined in the temporal setting, we refer the reader to an excellent survey article \cite{TempTreewidth}.

\subsection{Dense but highly structured temporal graphs}\label{Sec:OtherWidths}

Beyond treewidth, numerous other width measures for static graphs have been defined in the literature; see, for example, the recent paper of Brettell, Munaro, Paulusma and Yang~\cite{Brettell25_width} for a discussion of some of these and the relationships between them.  One of the best known of these other width measures is \emph{cliquewidth}, defined as follows.  

\begin{definition}[\cite{courcelle_upper_2000}]\label{def:cw}
The \emph{cliquewidth} of a static graph $G=(V,E)$ is the number of labels required to construct $G$ using only the following operations:
    \begin{enumerate}
    \item Creating a new vertex with label $i$.
    \item Taking the disjoint union of two labelled graphs.
    \item Adding edges to join all vertices labelled $i$ to all vertices labelled $j$, where $i \neq j$.
    \item Renaming label $i$ to label $j$.
\end{enumerate}
We refer to an algorithm which constructs a graph $G$ using the above operations as a \emph{cliquewidth construction} of $G$.
\end{definition}

The cliquewidth of a graph is bounded whenever the treewidth is bounded, but cliquewidth also takes small values for dense but highly structured graphs (for example, cliques and complete bipartite graphs have cliquewidth one and two respectively).  There is also similar algorithmic metatheorem, due to Courcelle, Makowsky and Rotics, which gives fpt-algorithms with respect to cliquewidth for problems definable in a slightly more restrictive fragment of logic \cite{courcelle_linear_2000}.

While there is no one natural way to extend the definition of treewidth to the temporal setting, it turns out to be much more obvious how to do this for cliquewidth; this leads to the following definition of temporal cliquewidth, where the only change from the static version is that, when adding all edges between a pair of classes, all such edges must appear at exactly the same timesteps.

\begin{definition}[\cite{Dense}]\label{def:temp-cw}
The \emph{temporal cliquewidth} of a temporal graph $\mathcal{G}=(G, \lambda)$ is the number of labels required to construct $\mathcal{G}$ using only the following operations:
    \begin{enumerate}
    \item Creating a new vertex with label $i$.
    \item Taking the disjoint union of two labelled graphs.
    \item Adding edges to join all vertices labelled $i$ to all vertices labelled $j$, where $i \neq j$, such that all the added edges are active at the same set of times $T$.
    \item Renaming label $i$ to label $j$.
\end{enumerate}
We refer to an algorithm which constructs a temporal graph $\mathcal{G}$ using the above operations as a \emph{temporal cliquewidth construction} of $\mathcal{G}$.
\end{definition}

The following NP-hard temporal problem has been shown to admit an fpt-algorithm parameterised by temporal cliquewidth.

\begin{framed}
\noindent
\textsc{Temporal $\Delta$-clique}\\
\textit{Input:} A temporal graph $\mathcal{G} = (G,\lambda)$ and two integers $\Delta$ and $h$.\\
\textit{Question:} Is there a set $V' \subseteq V(G)$ such that $|V'| \geq h$ and, for every $u,v \in V'$ and time $t \in [1,\Lambda(G)-\Delta]$, there exists $t' \in [t,t+\Delta]$ such that $t \in \lambda(uv)$?
\end{framed}

\noindent
This problem asks for a set of vertices in which each pair is connected by an edge at least once in every window of $\Delta$ consecutive timesteps.  Rather than leveraging the definition of temporal cliquewidth directly, the proof of this result relies on the fact that the existence of a temporal $\Delta$-clique is equivalent to the existence of a static clique of the same size in a specific auxiliary graph (which can be constructed efficiently from the temporal graph).  The key observation is that the cliquewidth of the input temporal graph can be used to bound the cliquewidth of this auxiliary graph, and the result then follows from the fact that the static \textsc{Clique} problem is in FPT parameterised by cliquewidth.

In order to apply temporal cliquewidth to obtain efficient parameterised algorithms for a wider range of problems, it is natural to ask whether there might exist a Courcelle-style metatheorem for temporal cliquewidth, giving tractability for any temporal graph problem definable in a suitable fragment of logic.  Such a metatheorem seems much more feasible for temporal cliquewidth than for any of the temporal analogues of treewidth, but at present this question remains open.

Several parameters for static graphs are known to be more restrictive than cliquewidth, in the sense that boundedness of one of these other parameters implies boundedness of cliquewidth, but the reverse implication does not hold.  Such parameters allow us to regain tractability in settings where restricting the cliquewidth is not enough.  These specialisations of cliquewidth also seem to lend themselves well to adaptation to the temporal setting.

The first such parameter we consider is modular width.  In the static setting, this is defined as follows.
\begin{definition}[\cite{gajarsky_parameterized_2013}]
    Suppose a static graph $G$ can be constructed by the algebraic expression $A$ which uses the following operations:
    \begin{enumerate}
        \item Creating an isolated vertex.
        \item Taking the disjoint union of two graphs.
        \item Taking the complete join of two graphs. That is, for graphs $G_1=(V_1,E_1)$ and $G_2=(V_2,E_2)$, $V(G_1\otimes G_2)=V(G_1)\cup V(G_2)$ and $E(G_1\otimes G_2)=E(G_1)\cup E(G_2)\cup \{(v,w):v\in V(G_1) \text{ and }w\in V(G_2)\}$.
        \item The substitution of graphs $G_1,\ldots, G_n$ into a graph $G'$ with vertices $v_1,\ldots,v_n$. This gives the graph $G'(G_1,\ldots,G_n)$ with vertex set $\bigcup_{1\leq i\leq n}V(G_i)$ and edge set $\bigcup_{1\leq i\leq n}E(G_i)\cup \{(v,w):v\in V(G_i), w\in V(G_j),\text{ and }(v_i,v_j)\in E(G')\}$.
    \end{enumerate}
    The width of an expression $A$ is the maximum number of operands in an occurrence of operation 4 in $A$. The \emph{modular-width} of $G$, written $MW(G)$, is this minimum width of an expression $A$ which constructs $G$.
\end{definition}

A key difference between modular width and cliquewidth is that graphs of bounded modular width have bounded diameter, whereas graphs having constant cliquewidth can contain arbitrarily long induced paths.  The same is true for the underlying graphs of temporal graphs with bounded cliquewidth and bounded temporal modular width; temporal modular width is formally defined as follows, adapting the static definition in a very similar way as for cliqewidth.  It is convenient here to use the alternative formalism for temporal graphs in which we specify the set of time-edges rather than the edge-set and labelling function.

\begin{definition}[\cite{Dense}]
    Suppose a temporal graph $\mathcal{G}$ can be constructed by the algebraic expression $A$ which uses the following operations:
    \begin{enumerate}
        \item Creating an isolated vertex.
         \item Taking the disjoint union of two temporal graphs.
         \item Taking the complete join of two temporal graphs at a set of times $T$. That is, for graphs $\mathcal{G}_1=((V_1,E_1),\lambda_1)$ and $\mathcal{G}_2=((V_2,E_2),\lambda_2)$, $V(\mathcal{G}_1\otimes \mathcal{G}_2)=V(\mathcal{G}_1)\cup V(\mathcal{G}_2)$ and $\mathcal{E}(\mathcal{G}_1\otimes \mathcal{G}_2)=\mathcal{E}(\mathcal{G}_1)\cup \mathcal{E}(\mathcal{G}_2)\cup \{(vw,t):v\in V(\mathcal{G}_1), w\in V(\mathcal{G}_2)\text{ and } t\in T\}$.
        \item The substitution of temporal graphs $\mathcal{G}_1,\ldots, \mathcal{G}_n$ into a temporal graph $\mathcal{G}'$ with vertices $v_1,\ldots,v_n$. This gives the graph $\mathcal{G}'(\mathcal{G}_1,\ldots,\mathcal{G}_n)$ with vertex set $\bigcup_{1\leq i\leq n}V(\mathcal{G}_i)$ and time-edge set $\bigcup_{1\leq i\leq n}\mathcal{E}(\mathcal{G}_i)\cup \{(vw,t):v\in V(\mathcal{G}_i), w\in V(\mathcal{G}_j),\text{ and }(v_iv_j,t)\in \mathcal{E}(\mathcal{G}')\}$.
    \end{enumerate}
    The width of an expression $A$ is the maximum number of operands in an occurrence of the operation 4 in $A$. The \emph{temporal modular-width} of $(G,\lambda)$ is this minimum width of an expression $A$ which constructs $(G,\lambda)$.
\end{definition}

Whilst in the static setting, a star has bounded modular width (more generally, any complete bipartite graph can be generated by first constructing two edgeless graphs of the appropriate size, then taking their complete join), this is not true for the temporal analogue if the edges of the star are active at different times.  However, any temporal graph whose underlying graph is a star does have bounded temporal cliquewidth; it is immediate from this observation that the problem \textsc{StarExp}, introduced in Section~\ref{Sec:TurningTemp}, is NP-hard on temporal graphs with constant temporal cliquewidth.  

It turns out that the additional restrictions imposed by bounding the temporal modular width are enough to make this problem tractable: \textsc{StarExp}$(c)$ is in FPT parameterised by the temporal modular width of the input graph, for any constant $c$ \cite{Dense}.  The crucial observation to prove this result is that, if the temporal modular width of a star is at most $k$, then the leaves can be partitioned into at most $k$ classes such that, for any two vertices in the same class, the incident edges are active at precisely the same set of times.  If there are more than $c/2$ vertices in any one of these classes, we must have a no-instance to the problem, as we cannot even hope to visit all the vertices in this single class on a temporal walk.  Thus it remains only to deal with the case in which there are $O(k)$ vertices in total (recalling that $c$ is constant) in which case we can solve the problem by brute force in time bounded by a function of $k$.

The argument sketched above is in fact an example of kernelization in the temporal setting.  A parameterised problem is said to admit a \emph{kernel} of size $g(k)$ if there exists a polynomial-time algorithm which, given any instance of the problem, outputs an equivalent instance (in the sense that the answer is the same) of size at most $g(k)$.  Kernelization is often described as a rigorous theory of efficient preprocessing, and has been a hugely successful approach in the study of parameterised algorithms for static graph problems \cite{ParamAlgs}.  In the \textsc{StarExp} example, we obtain a linear kernel by first identifying the classes of equivalent vertices, then for each class of size greater than $c/2$ deleting arbitrarily chosen elements until it contains exactly $\lfloor c/2 \rfloor + 1$ vertices.

Continuing in this vein of defining ever-more restrictive structural parameters which can take small values on highly structured graphs regardless of their density, we now discuss the temporal analogue of \emph{neighbourhood diversity}.  This can be thought of as a non-recursive version of modular width, and is defined as follows (first introduced by Lampis \cite{lampis_algorithmic_2012} and adpated by Ganian \cite{ganian_using_2012} to describe uncoloured graphs). In a static graph, we define the \emph{neighbourhood} $N(v)$ of a vertex $v$ as the set of vertices which share an edge with $v$. 
\begin{definition} Two vertices $v$, $v'$ have the same \emph{type} if and only if $N(v)\setminus\{v'\}=N(v')\setminus\{v\}$.
A graph $G=(V,E)$ has \emph{neighbourhood diversity} at most $k$ if and only if there exists a partition of $V(G)$ into at most $w$ sets where all elements in the same set have the same type. We refer to this partition as a \emph{neighbourhood partition}.
\end{definition}

Again, there is a natural generalisation of this parameter to temporal graphs, due to Enright, Hand, Larios-Jones and Meeks~\cite{Dense}.

\begin{definition}
    The \emph{temporal neighbourhood} of a vertex $v$ in a temporal graph $(G, \lambda)$ is the set $TN(v)$ of vertex time pairs $(w, t)$ where $(w, t) \in TN(V)$ if and only if $vw \in E(G)$ and $t \in \lambda(vw)$.
\end{definition}

\begin{definition}
    Two vertices $u$, $v$ have the same \emph{temporal type} if and only if $\{(w,t) \in TN(u): w \neq v\} = \{(w,t) \in TN(v): w \neq u\}$. 
\end{definition}

\begin{definition}
    A graph $\mathcal{G}$ has \emph{temporal neighbourhood diversity} at most $k$ if and only if there exists a partition of $V(\mathcal{G})$ into at most $k$ sets where all elements in the same set have the same temporal type. We refer to this partition as a \emph{temporal neighbourhood partition}. 
\end{definition}

\noindent
It is often convenient to refer to the sets of vertices having the same temporal type as the \emph{classes} of the temporal neighbourhood partition.

It is easy to see that the class of graphs having bounded temporal neighbourhood diversity is a subclass of the set of graphs having bounded temporal modular width: we can construct the subgraph induced by each set in the temporal neighbourhood partition using the first three operations repeatedly, and then a single application of operation 4 is needed to add edges between the parts.  Again, it turns out that these stronger restrictions lead to tractability for more problems.  To illustrate this, we consider the temporal version of the \textsc{Graph Burning} problem.  In the static problem, first proposed by Bonato Janssen and Roshanbin~\cite{DBLP:conf/waw/BonatoJR14}, a fire is placed at a new vertex in each time-step and the fire spreads along incident active edges. The problem asks whether, after $h$ placements of fire, all vertices are burning. \textsc{Graph Burning} is NP-hard on general graphs \cite{DBLP:journals/dam/BessyBJRR17} and was recently shown to be in FPT parameterised by static modular width \cite{DBLP:journals/algorithmica/KobayashiO22}.  To define its temporal analogue, we consider the following process, as described by Enright, Hand, Larios-Jones and Meeks~\cite{Dense}.
\begin{enumerate}
    \item At time $t = 0$ a fire is placed at a chosen vertex. All other vertices are unburnt.
    \item At all times $t \geq 1$, the fire spreads, burning all vertices $u$ adjacent to an already burning vertex $v$ where the edge between $u$ and $v$ is active at time $t$. Then, another fire is placed at a chosen vertex.
    \item This process ends once all vertices are burning.
\end{enumerate}
A sequence of vertices at which fires are placed is called a \emph{strategy}, and a strategy is said to be \emph{successful} if every vertex in the graph is burning after a strategy is played.  We can now give the definition the computational problem.

\begin{framed}
\noindent
\textsc{Temporal Graph Burning}\\
\textit{Input:} A temporal graph $(G, \lambda)$ and an integer $h$.\\
\textit{Question:} Does there exist a  successful burning strategy for $(G, \lambda)$ of length less than or equal to $h$?
\end{framed}

In contrast with the static version, \textsc{Temporal Graph Burning} turns out to be NP-hard even when restricted to temporal graphs of constant modular width \cite{Dense}.  However, \textsc{Temporal Graph Burning} is in FPT parameterised by the temporal neighbourhood diversity of the input graph \cite{Dense}.  The key fact that gives rise to an efficient algorithm in this case is that the total number of fires that must be placed in order to obtain a successful strategy depends only on
\begin{enumerate}
\item the set of classes in which fires are placed, and
\item the order in which the \emph{first} fire in each such class is placed.
\end{enumerate}
Thus, to search for a successful strategy of the desired length, we can consider in turn each possibility for the set of classes in which fires are placed and the order in which a fire is first placed in these classes, as this number of possibilities is bounded by a function of the temporal neighbourhood diversity.  For each possibility, it is then possible (with some care) to determine the minimum length of a successful strategy in polynomial time.

Another problem for which parameterisation by temporal neighbourhood diversity turns out to be somewhat useful is \textsc{SingMinReachDelete}, as introduced in Section~\ref{Sec:Tree-like}.  This problem turns out to be in FPT when parameterised simultaneously by the temporal neighbourhood diversity and the maximum number of times at which any edge appears \cite{Dense}.  The argument uses similar ideas to the algorithm for \textsc{Temporal Graph Burning} -- namely that most of the key information about a solution depends on the classes involved, rather than the specific vertices -- to show that it suffices to solve a collection of instances \textsc{Integer Quadratic Programming} that meet the conditions of Lokshtanov's fpt-algorithm for this problem~\cite{Lokshtanov_IQP}.

We conclude the discussion of this hierarchy of parameters by discussing briefly the time needed to compute the values of temporal cliquewidth, temporal modular width and temporal neighbourhood diversity on temporal graphs.  There exist fairly straightforward polynomial-time algorithms to compute the temporal neighbourhood diversity and temporal modular width of any input temporal graph \cite{Dense}, but NP-hardness of computing temporal cliquewidth follows immediately from the NP-hardness of its static counterpart.  It remains open whether there exist efficient approximation algorithms for temporal cliquewidth, as is the case for static cliquewidth.

Finally, in this section, we mention a parameter of a different flavour -- not a width measure -- that has recently been defined on temporal graphs and is again well-placed to describe graphs that are potentially very dense but have algorithmically useful structure.  A static graph is said to be \emph{$c$-closed} if, for every two distinct vertices $u$ and $v$ which share at least $c$ common neighbours, there is an edge between $u$ and $v$; this notion is inspired by the triadic closure property often observed in social networks, i.e.~that individuals with many common friends are likely to be friends themselves \cite{DBLP:conf/icalp/FoxRSWW18,DBLP:journals/siamcomp/FoxRSWW20}.  The \emph{closure number} of a graph, defined as the minimum $c$ for which the graph is $c$-closed (noting that this is well-defined since every $n$-vertex graph is necessarily $n$-closed), has proven to be a useful parameter in the design of fpt-algorithms \cite{DBLP:journals/siamdm/KoanaKS22,DBLP:journals/algorithmica/KoanaKS23a,DBLP:journals/algorithmica/KoanaKS23}.  A temporal analogue was recently introduced by Davot, Enright, Madathil and Meeks \cite{TempC-Closed}, based on the idea that if two individuals have many common contacts during a short time interval then we should expect them to have contact with each other around the same time, but not necessarily during this same interval.  This notion is formalised in the following definition.

\begin{definition}
  For integers $\Delta_0, \Delta_1, \Delta_2 \geq 0$ and $ c \geq 1$, a temporal graph $\mathcal{G} = (G, \lambda)$ is \emph{$(\Delta_0, \Delta_1, \Delta_2, c)$-closed} if the following condition holds: for any two distinct vertices $u, v \in V(G)$ and any time-interval $[a, b]$ of length at most $\Delta_1 + 1$ (i.e., $b - a \leq \Delta_1$) with $a \geq 1 + \Delta_0 $ and $b \leq \Lambda(\mathcal{G}) - \Delta_2$,  if $u$ and $v$ have at least $c$ common neighbours during $[a, b]$, then $u$ and $v$ are adjacent to each other during $[a - \Delta_0, b + \Delta_2]$.  The \emph{$(\Delta_0,\Delta_1,\Delta_2)$-closure number} of a temporal graph $\mathcal{G}$ is the smallest $c$ for which it is $(\Delta_0, \Delta_1, \Delta_2, c)$-closed.
\end{definition}

Thus far, this parameter has only been used to address the problems of enumerating maximal cliques and other dense subgraphs; these problems are shown to be in FPT parameterised simultaneously by the closure number and a second parameter which limits how much the graph can change between consecutive timesteps \cite{TempC-Closed}.  The proof mimics the approach used to prove the analogous result for static graphs, providing a rare example of intuition from the static setting translating in a straightforward way to temporal graphs.  It will be interesting to see whether other temporal graph problems turn out to be efficiently solvable on graphs whose temporal closure number is small.

\section{Inherently temporal parameters}

In this section we discuss several kinds of parameters which have no analogue in the static setting, because they are inherently based on the timing information encoded in the temporal graph.  We consider three such families of parameters: ``local'' restrictions on the assignment of times to edges, restrictions based on the properties of temporal paths and walks in the graph, and finally a hierarchy of parameters capturing an algorithmically useful notion of temporal sparsity.

\subsection{Local temporal restrictions}

In this section, we discuss some of the simpler ways we can try to restrict the temporal structure of the graph.  All of the conditions described here are ``local'' in one of two senses: they can be verified either by examining independently the sets of times assigned to individual edges (or in some cases pairs of incident edges), or by considering each static snapshot independently.

Three of the most obvious ways to do this are as follows:
\begin{itemize}
\item restrict the number of edges appearing at each time;
\item restrict the number of times each edges appears; or
\item restrict the overall lifetime of the graph.
\end{itemize}
The first of these can alternatively be viewed as a restriction on the structure of the individual snapshots of the graph (requiring that each snapshot contains only a few edges) and so, as we have seen in Section~\ref{Sec:Tree-like}, this turns out not to be a particularly effective restriction.  We therefore turn our attention to the other two.

The maximum number of times each edge appears is sometimes called the \emph{temporality} of the temporal graph \cite{Mertzios19_connectivity}.  Many problems remain NP-hard on temporal graphs with temporality one, including \textsc{SingMinReachDelete} \cite{EdgeDel} and \textsc{Restless Temporal Path} \cite{Casteigts21_restless}, meaning that this parameter is not often useful on its own; however, it has been used successfully in combination with other structural parameters, as in the example of \textsc{SingMinReachDelete} parameterised simultaneously by temporality and temporal neighbourhood diversity discussed in Section~\ref{Sec:OtherWidths}.

Bounding the lifetime of the temporal graph also turns out to be of limited use: many problems remain NP-hard even when the lifetime is constant.  Again, this is true for both \textsc{SingMinReachDelete} (which is NP-hard for lifetime two \cite{EdgeDel}) and \textsc{Restless Temporal Path} (which is NP-hard for lifetime three \cite{Casteigts21_restless}), as well as a number of other reachability problems \cite{Tardis,DelayBetter}.  Just as for temporality, the lifetime has proved more useful in combination with additional structural parameters (including parameters based on the underlying graph, such as its treewidth) \cite{Cioni25_EdgeCover,EdgeDel,CountingPaths,Tardis}.  

Some slightly more involved restrictions on the times assigned to edges give rise to the notions of \emph{simple}, \emph{proper} and \emph{happy} temporal graphs \cite{Casteigts24_Happy}.  A temporal graph is said to be simple if each edge appears at exactly one timestep (i.e. if the graph has temporality one).  It is said to be proper if no vertex is incident with two edges at the same timestep (equivalently the maximum degree of any snapshot is one).  A temporal graph is happy if it is both simple and proper.  These restrictions have certain nice properties: for example, in a proper temporal graph there is no distinction between strict and non-strict temporal walks/paths.  However, even in happy temporal graphs, it remains NP-hard to compute the size of the largest (open) temporal component \cite{Casteigts24_Happy}, and we have already seen that the same is true for \textsc{SingMinReachDelete} \cite{EdgeExploration}.

\subsection{Path-based temporal restrictions}

Several promising parameters have recently been introduced that involve restrictions related to the existence of temporal paths (or related structures such as walks) in the graph.

To motivate the first such collection of parameters, recall that one of the challenges in considering paths and reachability in temporal graphs compared with static (directed or undirected graphs) is that reachability is not transitive: the fact there exist temporal paths from $u$ to $v$ and from $v$ to $w$ does not necessarily imply that there exists a temporal path from $u$ to $w$.  Temporal graphs in which this implication \emph{does} hold are said to be \emph{transitive}.  Casteigts, Morawietz and Wolf~\cite{Casteigts_trans} defined two temporal graph parameters describing the edit distance of a temporal graph from the class of transitive temporal graphs.

To define these parameters, the authors consider the \emph{(strict) reachability graph} of a temporal graph $\mathcal{G}=(G,\lambda)$; this is a directed graph with vertex-set $V(G)$ and arc set $\{(u,v): \text{ there exists a (strict) temporal path from } u \text{ to } v\}$.  A temporal graph is then transitive if and only if the corresponding reachability graph is transitive.

\begin{definition}
The \emph{vertex-deletion distance to transitivity} of a temporal graph is the minimum number of vertices whose deletion from its reachability graph results in a transitive directed graph.
\end{definition}

\begin{definition}
The \emph{arc-modification distance to transitivity} of a temporal graph is the minimum number of arcs that must be modified (added or removed) in the corresponding reachability graph to obtain a transitive directed graph.
\end{definition}

The problem of computing each of these parameters for a given temporal graph belongs to FPT parameterised by the parameter itself.

The two parameters were initially applied to the problem of determining whether there exist large \emph{open connected components} in a temporal graph, where an open connected component is a set $C$ of vertices such that, for every $u,v \in C$ there is a temporal path from $u$ to $v$ and from $v$ to $u$ (but it might be that all such paths use at least one vertex outside $C$).  It was shown that deciding whether there exists an open connected component of size at least $k$, while NP-hard in general, is in FPT parameterised by either the vertex-deletion distance or the arc-modification distance to transitivity \cite{Casteigts_trans}.  As these parameters are very new, they have not yet been applied to many other problems, but they seem to offer a promising route to tractable algorithms for problems involving temporal paths and reachability.

The second collection of path-related parameters is based not on the edit distance to a nice class, but rather on the number of simple structures needed to cover the temporal edges of the graph.  Deligkas et al.~\cite{Deligkas25_cover} define a number of parameters in this vein, based on the number of (strict or non-strict) temporal walks, paths or trails (which may revisit vertices but not edges) needed to cover each temporal edge exactly once.  Computing the number of such structures needed to cover the graph turns out to be NP-hard in nearly all cases, but a promising direction for future research is whether, given a solution to the covering problem (which might credibly be available in some applications, for example networks derived from transport networks where the routes taken by individual vehicles must jointly cover the edges), other NP-hard temporal graph problems become easier to solve.

\subsection{Parameters capturing temporal sparsity}

In this section we discuss a hierarchy of parameters that has been developed over the last few years, each of which captures in some sense the idea of a temporal graph being sparse with respect to time.

The first of these parameters to be introduced was the \emph{edge-interval-membership-width} of a temporal graph \cite{EdgeExplorationConf}.  Interestingly, this parameter is independent of the structure of the underlying graph (other than the total number of edges), depending only on the times assigned to each edge in the temporal graph.  Before defining this parameter, we consider a motivating example.

Suppose that 18th century K\"{o}nigsburg had no bridges, but instead its islands were connected by ferry routes, each of which had its own timetable.  An explorer of the city might then hope to use each ferry crossing exactly once before returning to their starting point, giving rise to the following computational problem.

\begin{framed}
\noindent
\textsc{TempEuler}\\
\textit{Input:} A temporal graph $\mathcal{G} = (G,\lambda)$.\\
\textit{Question:} Does there exist a closed (strict) temporal walk using each edge of the underlying graph exactly once?
\end{framed}

This problem is also referred to as \textsc{Eulerian Trail}, and is known to be NP-hard even if the input graph has temporality two \cite{MarinoEuler}; it is also NP-hard on graphs with feedback vertex number one and temporality three, and on graphs with vertex cover number two and temporality four \cite{EdgeExploration}.

There are some assignments of times to edges which make this problem simple, however.  Suppose, in an extreme example, that there is just a single boat operator running all the ferry routes in the city, and that he runs each ferry route for a single, continuous time interval each day.  In this case, there would only be a single option for the order in which we could hope to traverse the different crossings (assuming we wish to return to our starting point the same day), and it is easy to determine whether this order gives rise to a closed walk or not.

Now suppose that, due to increasing demand, the boat operator recruits an apprentice on one route, who will continue to run crossings for a short time after the head operator moves onto the next route.  In this case, there is a small element of choice in the order we could traverse the crossings: there are two crossings whose order could potentially be swapped.  However, this still gives a small number of possible orders to check, meaning that the problem remains tractable.  This idea -- that the number of edges in the temporal graph which are ``relevant'' at any point in time is not too large -- can be formalised in the definition of edge-interval-membership-width.\footnote{This parameter was originally referred to simply as ``interval-membership-width'', but here, as in other recent works, we us the longer name to avoid confusion with the other related width measures discussed in this section.}

\begin{definition}[\cite{EdgeExploration}]
The \emph{edge interval membership sequence} of a temporal graph $\mathcal{G} = (G,\lambda)$ is the sequence $(F_t)_{t \in [\Lambda(\mathcal{G})]}$ of edge-subsets of $G$ where $F_t := \{e \in E(G): \min \lambda(e) \leq t \leq \max \lambda(e)\}$.  The \emph{edge-interval-membership-width} of $\mathcal{G}$ is the integer $\textrm{imw}(G,\lambda) := \max_{t \in \Lambda(\mathcal{G})} |F_t|$.
\end{definition}

Thus, the edge-interval-membership-width of a temporal graph $\mathcal{G}$ is the maximum, taken over all timesteps $t$, of the number of edges that are active at time $t$ and/or are active both at some time before $t$ and at some time after $t$.  This is therefore independent of the number of times at which any edge appears, and also of the structure of the underlying graph: two temporal graphs $\mathcal{G}_1 = (G_1,\lambda_1)$ and $\mathcal{G}_2=(G_2,\lambda_2)$ are certain to have the same edge-interval-membership-width if there exists a bijection $\pi: E(G_1) \rightarrow E(G_2)$ such that, for all $e \in E(G_1)$, $\lambda_1(e) = \lambda_2(\pi(e))$, regardless of the (lack of) relationship between $G_1$ and $G_2$ -- the two underlying graphs might, for example, have very different numbers of vertices.

\begin{figure}
	\begin{center}
		\begin{tikzpicture}[xscale=.7,yscale=.7,knoten/.style={thick,circle,draw=black,fill=white},edge/.style={very thick}]
 
		\node[knoten] (a) at (0,0) {};
		\node[knoten] (b) at (0,4) {};
		\node[knoten] (c) at (4,4) {};
		\node[knoten] (d) at (4,0) {};

		\draw[edge] (a) to (b);
		\draw[edge] (b) to (c);
		\draw[edge] (c) to (d);
		\draw[edge] (d) to (a);

		\node (1) at (-0.5,2) {$1,3$};
		\node (2) at (2,4.5) {$2,4$};
		\node (3) at (4.5,2) {$5,7$};
		\node (4) at (2,-0.5) {$2,6$};
		
		\node (la) at (-0.5,-0.5) {$a$};
		\node (lb) at (-0.5,4.5) {$b$};
		\node (lc) at (4.5,4.5) {$c$};
		\node (ld) at (4.5,-0.5) {$d$};
		\end{tikzpicture}

\vspace{0.5cm}

\begin{tabular}{| c | c | c | c | c | c | c |}
\hline
$F_1$ & $F_2$ & $F_3$ & $F_4$ & $F_5$ & $F_6$ & $F_7$\\
\hline
$ab$ & $ab$ & $ab$ & ~ & ~ & ~ & ~\\
~ & $bc$ & $bc$ & $bc$ & ~ & ~ & ~\\
~ & ~ & ~ & ~ & $cd$ & $cd$ & $cd$ \\
~ & $ad$ & $ad$ & $ad$ & $ad$ & $ad$ & ~\\
\hline
\end{tabular}
\end{center}
\caption{A temporal graph and its edge interval membership sequence; the edge-interval-membership-width is three.}
\label{fig:eimw-example}
\commentAlt{Figure~\ref{fig:temp-example}: A temporal graph on four vertices, with edge $b$ active at times $1$ and $3$, $bc$ active at times $2$ and $4$, $cd$ active at times $5$ and $7$, and $ad$ active at times $2$ and $6$.}
\end{figure}

An example of a temporal graph and its edge interval membership sequence is given in Figure~\ref{fig:eimw-example}.  Note that the edge interval membership sequence and edge-interval-membership-width of a temporal graph can both clearly be computed in polynomial time.

As intimated above, \textsc{TempEuler} is in FPT parameterised by the edge-interval-membership-width of the input graph; the same is also true for \textsc{StarExp}$(c)$ for any $c$ \cite{EdgeExploration}.  Both results are proved via a straightforward dynamic program over the edge interval membership sequence: at each timestep from 1 to $\Lambda(\mathcal{G})$, we can consider all possibilities for how a partial solution up to this point interacts with the edges in the current set as this number of possibilities is bounded by a function of the edge-interval-membership-width.

Roughly speaking, a crucial property shared by \textsc{TempEuler} and \textsc{StarExp} that makes edge-interval-membership-width a useful parameter is the fact that the important information about a partial solution at time $t$ can be described in terms of the status of edges (e.g. whether a given edge has been visited), not the vertices.  However, for many problems we would additionally need to keep track of the status of a large number vertices, and in these cases edge-interval-membership-width does not seem to be so helpful.  Indeed, it was shown that \textsc{SingMinReachDelete} is NP-hard on temporal graphs of edge-interval-membership-width one \cite{EdgeExploration}.  This motivated the introduction of a vertex-based version of the parameter, which has an analogous definition.

\begin{definition}
The \emph{vertex-interval-membership-sequence} of a temporal graph $\mathcal{G} = (G,\lambda)$ is the sequence $(U_t)_{t \in \Lambda(\mathcal{G})}$ of vertex-subsets of $G$ where
$$U_t := \{v \in V(G): \exists i \leq t \leq j \text{ and } u,w \in V(G) \text{ such that } i \in \lambda(uv) \text{ and } j \in \lambda(wv)\}.$$  
The \emph{vertex-interval-membership-width} (or VIM-width) of $\mathcal{G}$ is the integer $\textrm{vimw}(\mathcal{G}) := \max_{t \in \Lambda(\mathcal{G})} |U_t|.$
\end{definition}
We note that in the definition above, we could take $u=w$.  We can equivalently define VIM-width in terms of the \emph{active window} of each vertex: for any $v \in V(G)$, the active window of $v$ is the interval 
\begin{align*}
[\min\{t: \exists \; e \text{ with }  & t \in \lambda(e) \text{ and } e \text{ incident with } v\}, \\ 
& \max\{t: \exists \; e \text{ with } t \in \lambda(e) \text{ and } e \text{ incident with } v].
\end{align*}
The VIM-width is then the maximum, over all times $t$, of the number of vertices whose active windows contain $t$.

Once again, it is easy to see that the vertex interval membership sequence and hence vertex-interval-membership-width can be computed in polynomial time.  An example of a temporal graph and its vertex interval membership sequence is given in Figure~\ref{fig:vimw-example}.

\begin{figure}
	\begin{center}
		\begin{tikzpicture}[xscale=.7,yscale=.7,knoten/.style={thick,circle,draw=black,fill=white},edge/.style={very thick}]
 
		\node[knoten] (a) at (0,0) {};
		\node[knoten] (b) at (0,4) {};
		\node[knoten] (c) at (4,4) {};
		\node[knoten] (f) at (4,0) {};
		\node[knoten] (d) at (8,4) {};
		\node[knoten] (e) at (8,0) {};

		\draw[edge] (a) to (b);
		\draw[edge] (b) to (c);
		\draw[edge] (c) to (f);
		\draw[edge] (f) to (a);
		\draw[edge] (c) to (d);
		\draw[edge] (d) to (e);
		\draw[edge] (e) to (f);

		\node (1) at (-0.5,2) {$1,3$};
		\node (2) at (2,4.5) {$2,4$};
		\node (3) at (4.5,2) {$3$};
		\node (4) at (2,-0.5) {$1$};
		\node (5) at (6,-0.5) {$5,7$};
		\node (6) at (8.5,2) {$6$};
		\node (7) at (6,4.5) {$5,6$};
		
		\node (la) at (-0.5,-0.5) {$a$};
		\node (lb) at (-0.5,4.5) {$b$};
		\node (lc) at (4,4.7) {$c$};
		\node (ld) at (8.5,4.5) {$d$};
		\node (le) at (8.5,-0.5) {$e$};
		\node (lf) at (4,-0.7) {$f$};
		\end{tikzpicture}

\vspace{0.5cm}

\begin{tabular}{| c | c | c | c | c | c | c |}
\hline
$U_1$ & $U_2$ & $U_3$ & $U_4$ & $U_5$ & $U_6$ & $U_7$\\
\hline
$a$ & $a$ & $a$ & ~ & ~ & ~ & ~\\
$b$ & $b$ & $b$ & $b$ & ~ & ~ & ~\\
~ & $c$ & $c$ & $c$ & $c$ & $c$ & ~ \\
~ & ~ & ~ & ~ & $d$ & $d$ & ~\\
~ & ~ & ~ & ~ & $e$ & $e$ & $e$ \\
$f$ & $f$ & $f$ & $f$ & $f$ & $f$ & $f$\\
\hline
\end{tabular}
\end{center}

\caption{A temporal graph and its vertex interval membership sequence; the vertex-interval-membership-width is four.}
\label{fig:vimw-example}

\commentAlt{Figure~\ref{fig:vimw-example}: A temporal graph on six vertices, with edge $b$ active at times $1$ and $3$, $bc$ active at times $2$ and $4$, $cd$ active at times $5$ and $6$, $de$ active at time $6$, $ce$ active at time $3$, $ef$ active at times $5$ and $7$, and $af$ active at time $1$.}
\end{figure}

As for edge-interval-membership-width, the natural way to prove that a problem is in FPT parameterised by VIM-width is via dynamic programming on the vertex interval membership sequence.  This approach was used to prove tractability for \textsc{SingMinReachDelete} \cite{EdgeExploration} and \textsc{Temporal Firefighter} \cite{Firefighter}.%
\footnote{In the static \textsc{Firefighter} problem (where the fire spreads over time but the graph does not change), the input consists of a graph $G$ together with a root vertex $r$, which is burning at time $t=0$.  The fire then spreads through the graph as follows: at each time $i \geq 1$, a non-burning vertex is chosen as defended, then the fire spreads to all non-defended vertices that are adjacent to some vertex burning at time $i-1$.  The process continues until the fire can no longer spread, and the computational problem asks whether there exists a sequence of defences that saves at least some number $k$ of the vertices from burning.  In \textsc{Temporal Firefighter}, we ask the same question, except that the graph (potentially) changes on each timestep, and at time $i$ the fire will only spread along edges that are active at that time.}  

Recently, a framework has been defined which abstracts sufficient conditions for a problem to admit a dynamic program of this kind over the vertex interval membership sequence \cite{VIM-TIM}.  Partial solutions in this framework must be encodable as so-called $(k,X)$-states of the static snapshots, where a $(k,X)$ state consists of a labelling of vertices in the graph with labels from the set $X$, together with a vector of $k$ integers (where these integers are of size at most polynomial in the size of the graph).  For example, to solve \textsc{Temporal Hamilton Path}, we could use the labels ``visited'', ``unvisited'' and ``current'' for vertices, together with a single integer recording the number of vertices visited so far.  Roughly speaking, a temporal graph problem is then said to be \emph{$(k,X)$-temporally uniform} if the $(k,X)$ state describing a partial solution up to time $t$ captures all the information needed to determine (in polynomial time) whether this partial solution can be extended to one with a given $(k,X)$-state at time $t+1$; it should also be possible to determine whether a candidate solution is indeed a solution to the problem by examining only the corresponding $(k,X)$-state at the final timestep.  To ensure that the problem is in FPT parameterised by VIM-width, we need a further refinement of this notion.  A problem is said to be \emph{$(k,X)$-locally temporally uniform} if it is temporally uniform and moreover respects certain conditions on which vertices' labels are relevant when determining compatibility of two consecutive $(k,X)$-states and acceptability of a final solution; informally, both of these should depend only on vertices in their active window at the relevant timestep.  Such requirements are easily satisfied in the case of \textsc{Temporal Hamilton Path}, since the a vertex can only change from ``unvisited'' to ``current'' or from ``current'' to ``visited'' if it is incident with an edge active at the time under consideration, while we can determine whether we have a valid solution at the final timestep by checking whether the number of vertices visited so far is equal to the total number in the graph.  For $(k,X)$-locally temporally uniform problems, it follows from these definitions that a dynamic program over the vertex interval membership sequence need only keep track of the labels of vertices in the current set in the sequence, along with perhaps some summary data (e.g. total number of vertices that have reached some state so far) which can be encoded in the vector of integers.  This means that any $(k,X)$-locally temporally uniform problem admits an fpt-algorithm parameterised by VIM-width, provided that $k$ and $|X|$ are bounded by constants.  The meta-algorithm has been used to show that \textsc{Temporal Hamilton Path}\footnote{The problem \textsc{Temporal Hamilton Path} asks, given a temporal graph $\mathcal{G}$, whether there exists a temporal path visiting every vertex of $\mathcal{G}$.} and \textsc{$\Delta$-Temporal Matching} (for $\Delta$ a constant) are in FPT parameterised by VIM-width.

While VIM-width seems to be very effective at ensuring tractability for otherwise challenging problems on temporal graphs, this comes at the price of being so restrictive that it is unlikely to take small values on many temporal graphs arising in real-world applications: for the VIM-width to be small (compared with the total number of vertices) we require that, at every timestep, nearly all of the vertices have either never had an active incident edge, or will never again have an active incident edge.

It is natural to ask whether we might overcome this by sacrificing some of the simplicity in the VIM-width definition, and taking into account the component structure at each time step as well as which vertices are isolated or not.  The first progress in this direction was due to Christodoulou et al.~\cite{christodoulou_making_2024}, who defined three parameters related to each of edge-interval-membership-width and vertex-interval-membership-width that take into account the connectivity.  We begin by defining the edge versions.

The first parameter allows sets in the edge interval membership sequence to be split into subsets, provided that two edges belong to the same subset of $F_t$ whenever they are in the same connected component of the static graph obtained by taking the union of the edges in the first $t$ snapshots.  Here, $G_{\leq}(t)$ is used to denote the static graph obtained from the temporal graph $\mathcal{G} = (G,\lambda)$ by taking the vertex-set to be $V(G)$ and the edge-set to be $\{e \in E(G): [t] \cap \lambda(e) \neq \emptyset\}$.  Note that, if $u$ and $v$ belong do different connected components of $G_{\leq}(t)$, then not only do they belong to different connected components of every snapshot up to and including time $t$, but also there is no path between $u$ and $v$ consisting only of edges that appear at or sometime before time $t$, and in particular there is no temporal path between the two arriving at or before time $t$.  The intuition behind the following definition is that, when solving many natural problems, any two vertices whose active windows contain the time $t$ but which belong to different connected components of $G_{\leq}(t)$ can, in some sense, be considered independently in partial solutions.

\begin{definition}[\cite{christodoulou_making_2024}]\label{def:CVIM}
For each time $t\in[\Lambda]$ and connected component $C$ in $G_{\leq}(t)$, let $\Psi_{\leq}(\mathcal{G},t,C)=V(C)\cap F_t$ be the $\leq$\emph{-connected bag} at time $t$ of $\mathcal{G}$ and $C$, where $F_t$ is the bag at time $t$ of the edge interval membership sequence of $\mathcal{G}$. Let $\mathcal{F}_{\leq}(t)=\{\Psi_{\leq}(\mathcal{G},t,C)\, :\, C\text{ is a connected component of }G_{\leq}(t)\}$. The \emph{$\leq$-connected-interval-membership width} is given by $\max_{t\in[\Lambda],\Psi\in\mathcal{F}_{\leq}(t)}|\Psi|$.
\end{definition}

Thus there is a single bag associated with time $\Lambda$, and this is identical to the corresponding bag of the edge interval membership sequence, but at earlier times $t$ the bags of the edge interval membership sequence are split according to their connected components in $G_{\leq}(t)$.  The \emph{$\geq$-connected-interval-membership width} is defined analogously, by considering for each time $t$ the set of edges appearing at or later than time $t$; for this parameter, therefore, we must have a single bag at time $1$ and later bags are split by connectivity.  These two notions are incomparable, but both are upper-bounded by the edge-interval-membership-width of the temporal graph.  These two notions of connected-interval-membership-width are further generalised by the \emph{bidirectional connected-interval-membership-width}.

\begin{definition}[\cite{christodoulou_making_2024}]
    Let $\psi_{\leq}(\mathcal{G})$ and $\psi_{\geq}(\mathcal{G})$ be the $\leq$- and $\geq$-connected-interval-membership width of the temporal graph $\mathcal{G}$, respectively. Then, the bidirectional connected-vertex-interval-membership width $\psi_{\sim}(t)$ of a temporal graph $\mathcal{G}$ at time $t$ is
    
    $
       \psi_{\sim}(t) =\left\{ \begin{array}{ll} \max\{\psi_{\leq}(\mathcal{G}_{\leq}(t-1)),\psi_{\geq}(\mathcal{G}_{\geq}(t+1)), |F_t(\mathcal{G})|\} & \text{if }1<t<\Lambda,\\
       \psi_{\geq}(\mathcal{G}) & \text{if } t=1,\\
       \psi_{\leq}(\mathcal{G}) & \text{if }t=\Lambda,
       \end{array}
       \right.        
    $\\
    where $F_t(\mathcal{G})$ is the bag at time $t$ of the edge interval membership sequence of $\mathcal{G}$.
    The \emph{bidirectional connected-interval-membership-width} of $\mathcal{G}$ is $\min_{t\in[\Lambda]}\psi_{\sim}(t)$.
\end{definition}

\begin{figure}
\centering
\includegraphics[width=0.6\linewidth,page=6]{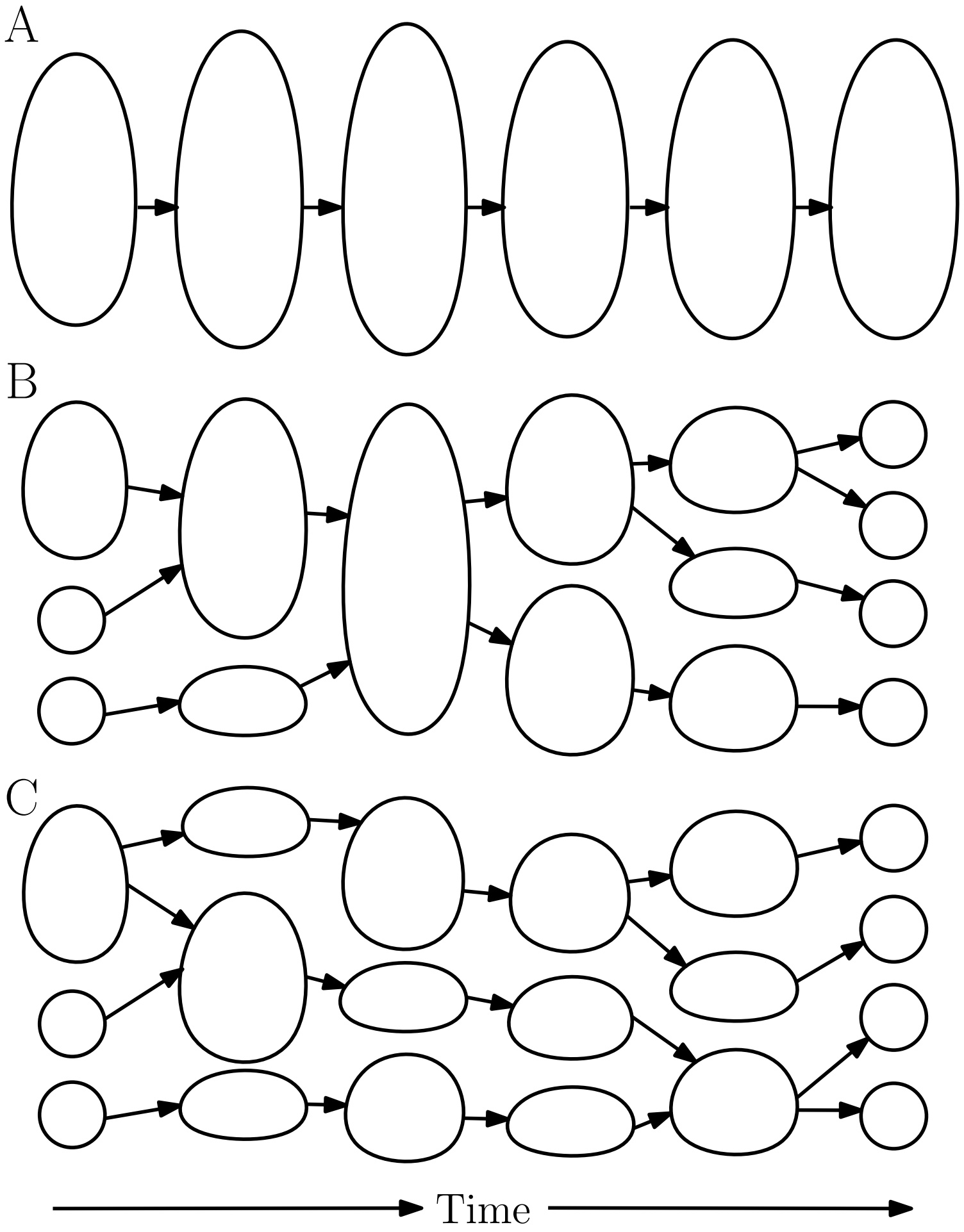}
\caption{Schematics of possible decompositions of the vertices in their active window at each time $t$ associated with the VIM-width (top), bidirectional vertex-interval-membership-width (middle) and TIM-width (bottom).  For VIM-width, all vertices in their active window at time $t$ must belong to the same bag, for all $t$.  For bidirectional vertex-interval-membership-width, there exists \emph{some} $t$ for which all vertices in their active window at time $t$ belong to the same bag (for $\geq$- or $\leq$-connected-interval-membership width this bag must be the first or last respectively).  For TIM-width, there need not be any time $t$ at which all vertices in their active window at time $t$ are in the same bag, provided that the bags form a tree structure.  Figure reproduced from \cite{VIM-TIM} with the authors' permission.}
\label{fig:tim-cim-vim}
\commentAlt{Figure~\ref{fig:timw-example}: Image fully described in text/caption.}
\end{figure}

\noindent
While the definitions of $\leq$-connected-interval-membership width and $\geq$-connected-interval-membership width require that there be a single bag containing all vertices whose active intervals contains $\Lambda$ or $1$ respectively, for bidirectional connected-interval-membership-width we can choose any one time $t$ such that all vertices whose active intervals contain $t$ belong to a single bag, and split bags of the edge interval membership sequence according to appropriate connectivity criteria at times both before and after $t$.  This is illustrated diagrammatically in Figure~\ref{fig:tim-cim-vim}.

All three of these width parameters can be computed in polynomial time \cite{christodoulou_making_2024}.  Moreover, \textsc{TempEuler} is also in FPT parameterised by the $\leq$-connected-interval-membership-width, the $\geq$-connected-interval-membership-width or the bidirectional connected-interval-membership-width \cite{christodoulou_making_2024}, generalising the positive result for \textsc{TempEuler} parameterised by edge-interval-membership-width.  Christodoulou et al. \cite{christodoulou_making_2024} also obtain fpt-algorithms with respect to all three parameters for the following temporal version of $2$-colouring, which is known to be NP-complete even on temporal graphs whose underlying graphs have bounded treewidth \cite{Marino22_col}.

\begin{framed}
\noindent
\textsc{Temporal $2$-colouring}\\
\textit{Input:} A temporal graph $\mathcal{G} = (G,\lambda)$ and an integer $k \geq 2$.\\
\textit{Question:} Does there exist a function $f: V \times [\Lambda(G)] \rightarrow [k]$ such that, for every $e=uv \in E(G)$, there exists $t \in \lambda(e)$ with $f(u,t) \neq f(v,t)$.
\end{framed}

Christodoulou et al.~also defined vertex variants of $\leq$-connected-vertex-interval-membership-width, $\geq$-connected-vertex-interval-membership-width and bi\-di\-rec\-tion\-al connected-vertex-interval-membership-width in a similar way; these are also computable in polynomial time \cite{christodoulou_making_2024}.  \textsc{Temporal Firefighter} was shown to be in FPT parameterised by $\leq$-connected-vertex-interval-membership-width \cite{christodoulou_making_2024}, but turns out to be NP-hard even on temporal graphs having constant bidirectional connected-vertex-interval-membership-width \cite{VIM-TIM}.

A further recent generalisation comes in the form of \emph{tree-interval-membership-width (TIM-width)}.  The TIM-width of a temporal graph is upper-bounded by the bidirectional-vertex-interval-membership-width, but may be much smaller.  Formally, TIM-width is defined as follows.

\begin{definition}[\cite{VIM-TIM}]\label{def:TIMW}
    We say a triple $(T,B,\tau)$ is a \emph{tree-interval-membership decomposition (TIM decomposition)} of a temporal graph $\mathcal{G}$ with lifetime $\Lambda$ if $T$ is a labelled directed tree, where $B = \{B(s) : s\in V(T)\}$ is a collection of subsets of $V(\mathcal{G})$, called \emph{bags}, and $\tau: B\to [\Lambda]$ is a function which labels each bag with a time, satisfying:
    \begin{enumerate}
        \item For all vertices $v\in V(\mathcal{G})$ and times $t\in [\Lambda]$, there exists a unique node $i\in V(T)$ such that $\tau(B(i))=t$ and $v$ appears in a unique bag $B(i)$.
        \item For all time-edges $(uv,t)\in\mathcal{E}(\mathcal{G})$, there exists a node $i\in V(T)$ such that $\{u,v\}\subseteq B(i)$ and $\tau(B(i))=t$.
        \item The set of arcs of $T$ is given by $\{(i,j) : B(i)\cap B(j)\neq \emptyset \text{ and } \tau(B(j))=\tau(B(i))+ 1\}$.
    \end{enumerate}
The \emph{width} of a TIM decomposition is defined to be $\max\{|B(s)|:s\in V(T)\}$. The \emph{TIM width} of a temporal graph $\mathcal{G}$ is the minimum $\phi$ such that $G$ has a TIM decomposition of width $\phi$. 
\end{definition}

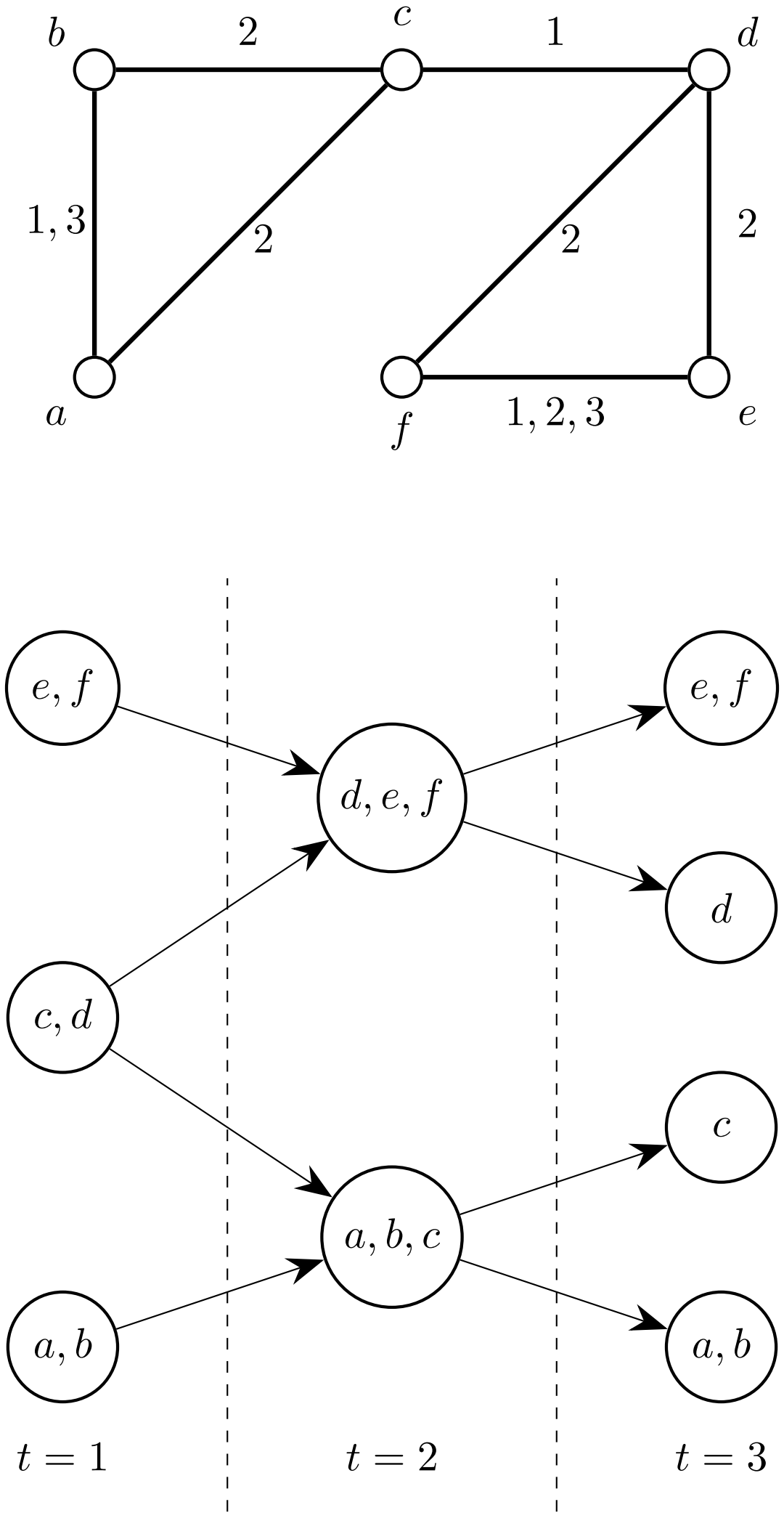
\begin{figure}
	\begin{center}
		\begin{tikzpicture}[xscale=.7,yscale=.7,knoten/.style={thick,circle,draw=black,fill=white},edge/.style={very thick}]
 
		\node[knoten] (a) at (0,0) {};
		\node[knoten] (b) at (0,4) {};
		\node[knoten] (c) at (4,4) {};
		\node[knoten] (f) at (4,0) {};
		\node[knoten] (d) at (8,4) {};
		\node[knoten] (e) at (8,0) {};

		\draw[edge] (a) to (b);
		\draw[edge] (b) to (c);
		\draw[edge] (c) to (d);
		\draw[edge] (d) to (e);
		\draw[edge] (e) to (f);
		\draw[edge] (a) to (c);
		\draw[edge] (d) to (f);

		\node (1) at (-0.5,2) {$1,3$};
		\node (2) at (2,4.5) {$2$};
		\node (3) at (2.2,1.8) {$2$};
		\node (4) at (6.2,1.8) {$2$};
		\node (5) at (6,-0.5) {$1,2,3$};
		\node (6) at (8.5,2) {$2$};
		\node (7) at (6,4.5) {$1$};
		
		\node (la) at (-0.5,-0.5) {$a$};
		\node (lb) at (-0.5,4.5) {$b$};
		\node (lc) at (4,4.7) {$c$};
		\node (ld) at (8.5,4.5) {$d$};
		\node (le) at (8.5,-0.5) {$e$};
		\node (lf) at (4,-0.7) {$f$};
		\end{tikzpicture}

\vspace{1cm}

\begin{tikzpicture}
\node[circle, draw, thick, minimum size=1cm] (t1_1) at (0,0) {$a,b$};
\node[circle, draw, thick, minimum size=1cm] (t1_2) at (0,3) {$c,d$};
\node[circle, draw, thick, minimum size=1cm] (t1_3) at (0,6) {$e,f$};
\node[circle, draw, thick, minimum size=1cm] (t2_1) at (3,1) {$a,b,c$};
\node[circle, draw, thick, minimum size=1cm] (t2_2) at (3,5) {$d,e,f$};
\node[circle, draw, thick, minimum size=1cm] (t3_1) at (6,0) {$a,b$};
\node[circle, draw, thick, minimum size=1cm] (t3_2) at (6,2) {$c$};
\node[circle, draw, thick, minimum size=1cm] (t3_3) at (6,4) {$d$};
\node[circle, draw, thick, minimum size=1cm] (t3_4) at (6,6) {$e,f$};
\draw[-{Stealth[scale=2]}] (t1_1) to (t2_1);
\draw[-{Stealth[scale=2]}] (t1_2) to (t2_1);
\draw[-{Stealth[scale=2]}] (t1_2) to (t2_2);
\draw[-{Stealth[scale=2]}] (t1_3) to (t2_2);
\draw[-{Stealth[scale=2]}] (t2_1) to (t3_1);
\draw[-{Stealth[scale=2]}] (t2_1) to (t3_2);
\draw[-{Stealth[scale=2]}] (t2_2) to (t3_3);
\draw[-{Stealth[scale=2]}] (t2_2) to (t3_4);
\node (t=1) at (0,-1) {$t=1$};
\node (t=2) at (3,-1) {$t=2$};
\node (t=3) at (6,-1) {$t=3$};
\draw[dashed] (1.5,-1.5) to (1.5,7);
\draw[dashed] (4.5,-1.5) to (4.5,7);
\end{tikzpicture}

\end{center}
\caption{An example of a temporal graph together with a TIM decomposition.}
\label{fig:tim-example}
\commentAlt{Figure~\ref{fig:timw-example}: A six vertex temporal graph together with a TIM decomposition which has nine bags.}
\commentLongAlt{Figure~\ref{fig:timw-example}: A temporal graph on six vertices, with edge $b$ active at times $1$ and $3$, $bc$ active at time $2$, $ac$ active at time $2$, $cd$ active at time $1$, $de$ active at time $2$, $ef$ active at times $1$, $2$ and $3$, and $df$ active at time $2$.  This has a TIM decomposition as follows.  There are three bags at time $1$: $B_1^1 = \{a,b\}$, $B_1^2 = \{c,d\}$ and $B_1^3 = \{e,f\}$.  There are two bags at time $2$: $B_2^1 = \{a,b,c\}$ and $B_2^2 = \{d,e,f\}$.  There are four bags at time $3$: $B_3^1 = \{a,b\}$, $B_3^2 = \{c\}$, $B_3^3 = \{d\}$, and $B_3^4=\{e,f\}$.  We have arcs from $B_1^1$ to $B_2^1$, from $B_1_2$ to $B_2^1$ and $B_2^2$, from $B_1^3$ to $B_2^2$, from $B_2^1$ to $B_3^1$ and $B_3^2$, and from $B_2^2$ to $B_3^3$ and $B_3^4$. }
\end{figure}

An example of a temporal graph and a TIM decomposition is given in Figure~\ref{fig:tim-example}.  At the time of writing, it is conjectured but not yet proven that the TIM-width of a temporal graph can be computed in polynomial time.  Figure~\ref{fig:tim-cim-vim} illustrates schematically how the sets of vertices in their active window at each time $t$ might potentially be split into bags in each of the three kinds of decompositions.

As for VIM-width, some properties of temporal graph problems that are sufficient to guarantee the existence of an fpt-algorithm via dynamic programming over the TIM decomposition have recently been encapsulated in a meta-algorithm.  The requirements are similar to those for VIM-width, but somewhat stronger.  Problems satisfying these properties are said to be \emph{component-exchangeable temporally uniform}; roughly speaking, in addition to the requirements of being locally temporally uniform, this enforces that the validity of transitions between consecutive states and acceptability of the final state can be checked by considering different connected components of the relevant snapshot independently \cite{VIM-TIM}.  Using this meta-algorithm, \textsc{Temporal Hamilton Path}, \textsc{$\Delta$-Temporal Matching} and \textsc{SingMinReachDelete} have all been shown to belong to FPT parameterised by TIM-width \cite{VIM-TIM}.  However, the authors also show that \textsc{Temporal Firefighter}, which is known to be in FPT parameterised by VIM-width, is NP-hard even on temporal graphs of constant TIM-width.


\section{Future challenges}

In spite of the large number of temporal graph parameters discussed in this article, as a community, we have only just begun to scratch the surface in understanding what properties of temporal graphs lead to tractability for many natural problems.  One of the tools most lacking, when compared with the static setting, is general metatheorems that guarantee problems having particular properties (e.g., being expressible in a suitable fragment of logic) are always tractable with respect to a given parameter.  Recent attempts to formalise properties that guarantee the existence of fpt-algorithms with respect to VIM-width and TIM-width make some progress in this direction, but the results are not as easy to apply as the celebrated meta-theorems (such as Courcelle's theorem for treewidth) in the static setting.  While a widely-applicable logic-based metatheorem for a temporal analogue of treewidth seems a very challenging goal (given that there is not yet a single definition of temporal treewidth that has proved amenable to dynamic programming approaches for a wide range of problems), there is perhaps more hope of obtaining an analogue of the static metatheorem for temporal cliquewidth.

More generally, in the search for restrictions of temporal graphs that give wide\-spread tractability, there are many approaches in the static setting that have not yet been widely explored in the context of temporal graphs.  One of these is geometric representations of temporal graphs: in static graphs, many NP-hard problems become polynomial-time solvable in interval graphs \cite{GolumbicBook} or more general geometric models, such as disc graphs.  Aside from some preliminary results concerning temporal interval graphs (in which every snapshot must be an interval graph) together with some restrictions on changes permitted between consecutive snapshots \cite{Fluschnik20_separators, Hermelin23_interval}, there has been very little work on temporal graphs derived from geometric representations in this way.  However, the study of such graphs seems well-motivated from an application perspective: interesting and highly temporal networks based on proximity of moving entities (e.g., contact between individuals for epidemiology, or proximity between sensors for communication) are naturally modelled in this way.

Another direction that has proved highly fruitful in the static setting is the study of classes excluding certain (induced) subgraphs or minors.  The simplest way to apply this idea in the temporal setting would be to exclude specific substructures from appearing in the underlying graph, or perhaps in any snapshot.  However, recall (from Section~\ref{Sec:Tree-like}) that many temporal problems remain intractable even when the underlying graph (and hence every snapshot) is acyclic, so restricting the underlying graph alone is likely to be of limited use.  A more promising approach might be to use a notion of temporal subgraphs and/or minors.  Unsurprisingly, there are many reasonable ways in which to define a temporal subgraph; translating the concept of minors to the temporal setting is even less straightforward (as is the case for minors in directed graphs) since it is hard to see how to define edge contractions in a way that does not create new temporal paths.  However, in spite of these undeniable challenges, the study of temporal graphs excluding specific temporal substructures seems an important direction for future work.

From a practical perspective, given the relevance of temporal graphs in many applications, one would hope to find algorithmically useful parameters describing properties that are observed in at least some real-world temporal networks.  To this end, a much more systematic study of the structural properties of temporal graphs arising in different application domains is needed; ideally, this might inspire new ways to define parameters based on applications under consideration.

\section*{Acknowledgements}

The author's work in this area has been supported by EPSRC grants\linebreak EP/T004878/1 and EP/V032305/1.  The author is grateful to Laura Larios-Jones and David Kutner for some helpful suggestions while preparing the manuscript.

 \bibliographystyle{amsplain}
 \bibliography{meeks_bcc}

\end{document}